\documentclass[11pt,a4paper]{article}
\usepackage[margin=25mm,top=24mm,bottom=24mm]{geometry}
\usepackage{fontspec}
\usepackage{amsmath,amssymb,amsthm}
\usepackage[unicode,hidelinks]{hyperref}
\hypersetup{pdftitle={A proof of Popa’s conjecture on Cartan subalgebras in Bernoulli crossed products},pdfauthor={Yafei Zhao},pdfsubject={Cartan rigidity for Bernoulli actions of nonamenable groups}}
\newtheorem{thm}{Theorem}[section]
\newtheorem*{mainintro}{Main Theorem}
\newtheorem{lem}[thm]{Lemma}
\newtheorem{prop}[thm]{Proposition}
\newtheorem{cor}[thm]{Corollary}
\numberwithin{equation}{section}
\newcommand{\U}{\mathcal U}
\newcommand{\N}{\mathcal N}
\newcommand{\K}{\mathcal K}
\newcommand{\HH}{\mathcal H}
\DeclareMathOperator{\pr}{pr}
\newcommand{\PP}{\mathcal P}
\newcommand{\EE}{\mathbb E}
\newcommand{\Prob}{\mathbb P}
\newcommand{\eps}{\varepsilon}
\newcommand{\one}{\mathbf 1}
\newcommand{\id}{\mathrm{id}}
\newcommand{\ot}{\otimes}
\DeclareMathOperator{\Law}{Law}
\DeclareMathOperator{\supp}{supp}
\DeclareMathOperator{\Ad}{Ad}
\DeclareMathOperator{\diag}{diag}
\newcommand{\MainTheoremStatement}{%
Suppose that \(G\) is a countable nonamenable discrete group and \(G\curvearrowright(X,\mu)=(X_0,\mu_0)^G\) is the Bernoulli shift with nontrivial standard probability base \((X_0,\mu_0)\). Then \(L^\infty(X,\mu)\) is the unique Cartan subalgebra of \(L^\infty(X,\mu)\rtimes G\) up to unitary conjugacy.%
}
\title{\bfseries A proof of Popa’s conjecture on Cartan subalgebras\\in Bernoulli crossed products}
\author{Yafei Zhao}
\date{}

\begin{document}
\maketitle
\begin{abstract}
In this paper we prove Popa's conjecture that if \(G\) is a countable nonamenable discrete group and \mbox{\(G\curvearrowright X\)} is a Bernoulli shift with nontrivial standard probability base, then \(L^\infty(X)\) is the unique Cartan subalgebra of \(L^\infty(X)\rtimes G\) up to unitary conjugacy.
\end{abstract}

\begingroup

\par
\endgroup

\section{Introduction}

The group measure space construction associates to each free ergodic probability measure preserving (pmp) action \(G\curvearrowright(X,\mu)\) of a countable discrete group on a standard probability space the von Neumann algebra \(L^\infty(X)\rtimes G\). The canonical subalgebra \(L^\infty(X)\) is a Cartan subalgebra, that is, a maximal abelian von Neumann subalgebra whose unitary normalizer generates the crossed product. By Singer's theorem~\cite{singer}, two such actions are orbit equivalent if and only if there is an isomorphism of their crossed products carrying one canonical Cartan subalgebra onto the other. Thus, if the Cartan subalgebra is unique up to unitary conjugacy, the crossed product alone determines the action up to orbit equivalence.

For countably infinite amenable groups, all such crossed products are isomorphic to the hyperfinite \(\mathrm{II}_1\) factor~\cite{connes}. Packer~\cite{packer} constructed uncountably many Cartan subalgebras of this factor, no two of which are unitarily conjugate.

In 2009, Popa~\cite{popa09} asked whether the crossed product associated with a Bernoulli shift of a countable nonamenable discrete group has a unique Cartan subalgebra. In 2013, he formulated this question as a conjecture, with uniqueness understood up to unitary conjugacy~\cite{popa13}. Ioana and Peterson later restated it in~\cite{survey,list}.

We prove this conjecture.

\begin{mainintro}[Theorem~\ref{main}]
\MainTheoremStatement
\end{mainintro}

For a countably infinite discrete group \(G\) and a nontrivial standard probability base, the Bernoulli crossed product has a unique Cartan subalgebra up to unitary conjugacy if and only if \(G\) is nonamenable. By separable reduction, we extend the uniqueness result to arbitrary nonamenable discrete groups (Corollary~\ref{general}).

When \(G\) is countable and nonamenable, the crossed product determines the Bernoulli shift up to orbit equivalence among free ergodic pmp actions of countable groups on standard probability spaces (Corollary~\ref{oe}). In his 2018 ICM survey, Ioana~\cite{survey} noted this consequence of Popa's conjecture for pairs of Bernoulli shifts. By Gaboriau's theorem~\cite{gaboriau}, the crossed product also determines the \(\ell^2\)-Betti numbers of \(G\) in every degree.

Popa and Vaes~\cite{pvfree} call a countable group \(\mathcal C\)-rigid if the crossed product of every free ergodic pmp action has a unique Cartan subalgebra up to unitary conjugacy. They proved \(\mathcal C\)-rigidity for nonabelian free groups, extending the result of Ozawa and Popa~\cite{op} for profinite actions. Other examples include non-elementary hyperbolic groups~\cite{pv}, certain amalgamated free products~\cite{ioafp} and weakly amenable properly proximal groups~\cite{bip}. For \(\mathbb Z\times\mathbb F_2\), however, uniqueness depends on the action. This group admits a free ergodic pmp action whose crossed product has two Cartan subalgebras that are not unitarily conjugate~\cite{pv10}.

A special case of Popa's conjecture concerns Cartan subalgebras arising from group measure space decompositions. For a Bernoulli shift \(G\curvearrowright X\) as in the main theorem, the question is whether \(L^\infty(X)\) and \(L^\infty(Z)\) are unitarily conjugate whenever
\[
 L^\infty(X)\rtimes G=L^\infty(Z)\rtimes\Lambda
\]
for a free ergodic pmp action \(\Lambda\curvearrowright Z\) of a countable group on a standard probability space. Ioana~\cite{ioana} proved \(W^*\)-superrigidity for Bernoulli shifts of infinite ICC groups with property~\((\mathrm T)\). Ioana, Popa and Vaes~\cite{ipv} proved the same for a class of groups including direct products of two infinite ICC groups with at least one nonamenable factor. In both cases the two Cartan subalgebras are unitarily conjugate. Ding~\cite{ding} considered shifts with diffuse base when \(G\) is a nonamenable ICC group that is weakly amenable with Cowling--Haagerup constant one. He proved unitary conjugacy when \(\Lambda\) acts by continuous automorphisms of a compact metrizable abelian group \(Z\) equipped with Haar probability measure.

For any countable nonamenable group \(G\), the Bernoulli crossed product admits no weakly compact Cartan subalgebra when the base is nonatomic or carries the uniform distribution on a finite set of at least two points~\cite{bip,dke}.

For the proof we take \(A=L^\infty(X)\) and \(M=A\rtimes G\). We assume that a Cartan subalgebra \(D=L^\infty(Y,\nu)\subset M\) is not unitarily conjugate to \(A\). We denote by \(\sigma\) the joint spectral measure of the left action of \(A\) and the right action of \(D\) at \(1\in L^2(M)\). By Popa's intertwining criterion~\cite{popa} and the Cartan conjugacy criterion~\cite{op}, almost all conditional measures over \(Y\) are nonatomic (Section~\ref{sec:spectral}). In Section~\ref{sec:erase} we realize the bimodule \(\HH_s\) of the tensor length deformation by resampling each coordinate independently with probability \(1-s\). Nonamenability and a compression estimate for one coordinate imply \(\sigma\perp\mu\otimes\nu\) (Section~\ref{sec:compression}).

Using the unitary normalizer of \(D\), we couple samples from \(\sigma\) along Bernoulli orbits. We compare likelihood ratios on a regular tree to bound return counts and total variation (Section~\ref{sec:tree}). The return estimates imply convergence in probability of weighted orbit averages along a subsequence (Section~\ref{sec:averages}). In Section~\ref{sec:proof} we combine this convergence with nonatomicity and the total variation bound to identify the \(A\)-\(A\) spectral measure class of \(L^2(M)\ot_D L^2(M)\) with \([\mu\otimes\mu]\). By the compression estimate, the \(D\)-\(A\) spectral measure class of \(\HH_s\ot_D L^2(M)\) then has a nonzero absolutely continuous component with respect to \(\nu\otimes\mu\) for all \(0<s<1\). Since \(\sigma\perp\mu\otimes\nu\), a second application of the total variation bound shows that the same class is singular for \(s\) sufficiently close to one. This contradiction proves the main theorem.

\section{Spectral measures and orbit couplings}\label{sec:spectral}

Unless otherwise stated, we work under the hypotheses of the main theorem. Our conventions are \((gx)_i=x_{g^{-1}i}\) and \(u_g f u_g^*=f\circ g^{-1}\) for \(g,i\in G\) and \(f\in A\). The Bernoulli shift is essentially free and mixing, so \(M\) is a \(\mathrm{II}_1\) factor and \(A\) is Cartan. We identify an arbitrary Cartan subalgebra \(D\subset M\) with \(L^\infty(Y,\nu)\), where \(\nu\) is induced by the normalized trace \(\tau\). Both \(A\) and \(D\) are diffuse, since a minimal projection in a maximal abelian subalgebra would be minimal in \(M\).

In the countable case we work with standard probability spaces and separable Hilbert spaces. An \(M\)-\(N\) bimodule is a Hilbert space with commuting normal unital \(*\)-representations of \(M\) and \(N^{\mathrm{op}}\)~\cite{ipv}. Inner products are linear in the first variable. For a von Neumann subalgebra \(B\) of a tracial von Neumann algebra \((N,\tau)\), we denote the trace-preserving conditional expectation by \(E_B\) and the unitary normalizer by \(\N_N(B)=\{u\in\U(N):uBu^*=B\}\).

For an \(L^\infty(S,\alpha)\)-\(L^\infty(T,\beta)\) bimodule, we denote the joint projection-valued measure of the left and right actions by \(P\) and the spectral measure of a vector \(\xi\) by \(\mu_\xi\). For Borel sets \(B\subseteq S\), \(C\subseteq T\) and \(E\subseteq S\times T\),
\[
 P(B\times C)\xi=\one_B\xi\one_C,\qquad \mu_\xi(E)=\|P(E)\xi\|^2.
\]
A finite positive measure \(\eta\) on \(S\times T\) is a \emph{control measure} for \(P\) if \(\eta(E)=0\Longleftrightarrow P(E)=0\) for every Borel set \(E\). The class \([\eta]\) of measures equivalent to \(\eta\) is the \emph{spectral measure class} of the bimodule~\cite{fv}. Each \(\mu_\xi\) is absolutely continuous with respect to \(\eta\), but need not be equivalent to it.

The joint spectral measure \(\sigma\) of \(1\in L^2(M)\) for the left action of \(A\) and the right action of \(D\) is a probability measure on \(\Omega=X\times Y\) with marginals \(\sigma_X=\mu\) and \(\sigma_Y=\nu\). We have
\begin{equation}\label{joint}
 \sigma(B\times C)=\tau(\one_B\one_C),\qquad
 \sigma(dx,dy)=\sigma_y(dx)\nu(dy).
\end{equation}
In particular, \(E_D(f)(y)=\int_X f\,d\sigma_y\) for \(f\in A\) and almost every \(y\).

By separability of the predual and regularity of \(D\), there is a countable subgroup \(\Gamma\le\N_M(D)\) with \((D\cup\Gamma)''=M\). Each \(v\in\N_M(D)\) acts on \(Y\) by the measure-preserving transformation determined by \(vdv^*=d\circ v^{-1}\) for \(d\in D\). The action of \(\Gamma\) is ergodic since \(D^\Gamma\subseteq Z(M)\). We use Borel representatives of the countable group actions on invariant conull sets. On \(\Omega\) we consider the commuting actions
\[
 T_g(x,y)=(gx,y),\qquad U_v(x,y)=(x,vy)\quad(g\in G,\ v\in\Gamma).
\]
For a strictly positive probability mass function \((p_g)_{g\in G}\), we define
\begin{equation}\label{control}
 \lambda=\sum_{g\in G}p_g(T_g)_*\sigma,\qquad
 \lambda(dx,dy)=\lambda_y(dx)\nu(dy).
\end{equation}

\begin{lem}\label{invariants}
\textup{(i)} The measure \(\lambda\) is a control measure for the \(A\)-\(D\) bimodule \(L^2(M)\). Its measure class is invariant under both \(T\) and \(U\). For \(\nu\)-almost every \(y\),
\[
 \sigma_y\ll\lambda_y=\sum_{g\in G}p_g\,g_*\sigma_y,\qquad
 \lambda_{vy}\sim\lambda_y\quad(v\in\Gamma).
\]

\textup{(ii)} Up to \(\lambda\)-null sets, the algebras of invariant functions are
\[
 \begin{aligned}
 L^\infty(\Omega,\lambda)^T &= \{f\circ\pr_Y:f\in L^\infty(Y,\nu)\},\\
 L^\infty(\Omega,\lambda)^U &= \{h\circ\pr_X:h\in L^\infty(X,\mu)\}.
 \end{aligned}
\]
\end{lem}
\begin{proof}
\textup{(i)} The spectral measure of \(u_g\) is \((T_g)_*\sigma\). Since the spectral projections commute with the left action of \(A\), any such projection annihilating all \(u_g\) vanishes on the dense span of the \(Au_g\). Thus \(\lambda\) is a control measure. Left multiplication by \(u_g\) and right multiplication by \(v^*\) implement \(T_g\) and \(U_v\) on the spectral projections, so both actions preserve the null sets of \(\lambda\). The formula for \(\lambda_y\) follows by disintegration of~\eqref{control}. Since \(v\) preserves \(\nu\), we have \(\lambda_{vy}\sim\lambda_y\) almost everywhere by disintegrating \((U_v)_*\lambda\sim\lambda\) over \(Y\). By countability the equivalence holds simultaneously for all \(v\in\Gamma\) on a conull set.

\textup{(ii)} The symbols \(L(M)\) and \(R(M)\) denote the algebras of left and right multiplication operators on \(L^2(M)\). The spectral projection of a \(T\)-invariant set commutes with \(L(M)\) and \(R(D)\), so it belongs to
\[
 L(M)'\cap R(D)'=R(M)\cap R(D)'=R(D).
\]
By maximal abelianness of \(A\), the spectral projection of a \(U\)-invariant set similarly belongs to \(L(A)\). The reverse inclusions follow directly from the definitions of \(T\) and \(U\).
\end{proof}

We use the following finite-measure version of Thorisson's shift-coupling theorem~\cite{thorisson}, as stated in~\cite[Corollary~1.3]{shinko}.

\begin{lem}[Equidecomposition of finite measures]\label{matching}
Suppose that a countable group acts by Borel automorphisms on a standard Borel space. If two finite positive measures \(\alpha,\beta\) agree on all invariant Borel sets, then there are positive measures \(\xi_k\) indexed by the group such that
\[
       \sum_k\xi_k=\alpha,\qquad \sum_k k_*\xi_k=\beta.
\]
\end{lem}

\begin{cor}\label{rootcoupling}
For each \(g\in G\), there exist random variables \(\omega=(x,y)\), \(\omega'\in\Omega\) and \(v\in\Gamma\) such that
\[
 \Law(\omega)=\Law(\omega')=\sigma,\qquad \omega'=U_v T_g\omega=(gx,vy)\quad\text{a.s.}
\]
The laws for \(g\) and \(g^{-1}\) can be chosen to correspond under \((\omega,\omega',v)\mapsto(\omega',\omega,v^{-1})\).
\end{cor}
\begin{proof}
Since \((T_g)_*\sigma\) and \(\sigma\) are absolutely continuous with respect to \(\lambda\) and have the same \(X\)-marginal, they agree on \(U\)-invariant sets by Lemma~\ref{invariants}\textup{(ii)}. Applying Lemma~\ref{matching} to the \(U\)-action and pulling the measures back by \(T_g\), we obtain finite positive measures \(\eta_v\) such that
\[
 \sum_{v\in\Gamma}\eta_v=\sigma,\qquad
 \sum_{v\in\Gamma}(U_v T_g)_*\eta_v=\sigma.
\]
The joint law of \((\omega,v)\) is specified by \(\Prob(\omega\in B,v=w)=\eta_w(B)\), and \(\omega'=U_v T_g\omega\) then has law \(\sigma\). We use the law of \((\omega',\omega,v^{-1})\) for \(g^{-1}\), averaging the two laws if \(g=g^{-1}\).
\end{proof}

We use \(\ot_B\) for the Connes relative tensor product over \(B\) with respect to the trace~\cite{pvfree}. For a subalgebra \(B\subset N\) of a tracial von Neumann algebra \(N\), we consider a left \(B\)-module \(W\) and a right \(B\)-module \(\HH\). For \(x,y\in N\) the inner products satisfy
\begin{equation}\label{tensor-inner}
 \begin{aligned}
 \langle x\ot_B\xi,y\ot_B\eta\rangle
   &=\langle E_B(y^*x)\xi,\eta\rangle &&(\xi,\eta\in W),\\
 \langle\xi\ot_B x,\eta\ot_B y\rangle
   &=\langle\xi E_B(xy^*),\eta\rangle &&(\xi,\eta\in\HH).
 \end{aligned}
\end{equation}
We use the canonical associativity isomorphisms for relative tensor products. For Hilbert spaces \(V,W\), we denote their Hilbert space tensor product by \(V\ot W\).

For \(C\in\{A,D\}\), we denote the underlying probability space of \(C\) by \((Z_C,m_C)\), so that \((Z_A,m_A)=(X,\mu)\) and \((Z_D,m_D)=(Y,\nu)\). On products of these spaces we use the product actions induced by \(G\curvearrowright X\) and \(\Gamma\curvearrowright Y\). An invariant measure class is ergodic if every invariant Borel set is null or conull. An \(M\)-\(M\) bimodule is irreducible if its only bounded bimodule endomorphisms are scalar multiples of the identity.

\begin{lem}\label{fusion}
Suppose that \(\HH\) is a nonzero irreducible \(M\)-\(M\) bimodule and \(C\in\{A,D\}\).

\textup{(i)} For each \(B\in\{A,D\}\), the \(C\)-\(B\) spectral measure class of \(\HH\) is ergodic on \(Z_C\times Z_B\).

\textup{(ii)} The \(C\)-\(A\) spectral measure class of \(\HH\ot_D L^2(M)\) is ergodic on \(Z_C\times X\).

In either case, every control measure \(\eta\) satisfies \(\eta\perp m\) or \(\eta\sim m\), where \(m\) denotes \(m_C\otimes m_B\) in \textup{(i)} and \(m_C\otimes\mu\) in \textup{(ii)}. If \(\eta\sim m\), then some unit vector has spectral measure \(m\).
\end{lem}
\begin{proof}
In both cases the normalizing unitaries implement the coordinate actions, so every control measure is quasi-invariant under the product action. The spectral projection \(P\) of an invariant set commutes with both outer actions of \(M\), since each coordinate algebra together with its normalizing group generates \(M\). In \textup{(i)} the irreducibility of \(\HH\) implies that \(P\) is scalar.

In \textup{(ii)}, we denote the left and right actions on \(\HH\ot_D L^2(M)\) by \(\ell\) and \(r\), respectively. By the joint spectral calculus and the preceding commutation relations,
\[
 P\in\bigl(\ell(C)\vee r(A)\bigr)\cap\bigl(\ell(M)\vee r(M)\bigr)'.
\]
In particular, every operator commuting with both outer actions commutes with \(P\). We first show that the range of the following isometry reduces \(P\), so that \(V^*PV\) is a projection.
\[
 V:\HH\longrightarrow\HH\ot_D L^2(M),\qquad V\xi=\xi\ot_D1.
\]
With \(L\) and \(R\) as in the proof of Lemma~\ref{invariants}, we have by maximal abelianness of \(D\)
\[
 (L(D)\vee R(M))'=L(D),\qquad L(D)\vee R(M)=L(D)'.
\]
The representation \(T\mapsto1\ot_D T\) of \(L(D)'\) is normal. Indeed, by the spectral theorem we can decompose the right \(D\)-module \(\HH\) as \(\bigoplus_i p_i L^2(D)\) with projections \(p_i\in D\). On the resulting direct sum \(\bigoplus_i p_i L^2(M)\), the operator \(1\ot_D T\) acts as \(\bigoplus_i T|_{p_i L^2(M)}\).

Since \(1\ot_D L(D)\) commutes with both outer actions, it commutes with \(P\). By invariance, \(P\) also commutes with \(1\ot_D R(M)\). Thus \(P\) commutes with \(1\ot_D T\) for all \(T\in L(D)'\), in particular with \(1\ot_D e_D\), where \(e_D\in L(D)'\) is the orthogonal projection onto \(L^2(D)\). By~\eqref{tensor-inner}, \(V^*(\xi\ot_D x)=\xi E_D(x)\) for \(x\in M\), so \(1\ot_D e_D=VV^*\).

For \(v\in\Gamma\), the formula
\[
 W_v(\xi\ot_D x)=\xi v\ot_D v^*x\qquad(\xi\in\HH,\ x\in M)
\]
defines a unitary with inverse \(W_{v^*}\), by~\eqref{tensor-inner} and \(E_D(v^*xv)=v^*E_D(x)v\). As \(W_v\) commutes with both outer actions, it commutes with \(P\). Since \(P\) commutes with \(VV^*\), we have \(PV=VQ\) for \(Q=V^*PV\). From \(V(\xi v)=(W_v V\xi)v\) we have
\[
 VQ(\xi v)=PV(\xi v)=(W_vPV\xi)v=V((Q\xi)v).
\]
Thus \(Q\) commutes with the right action of \(\Gamma\), as well as the left action of \(M\) and the right action of \(D\). As \((D\cup\Gamma)''=M\), irreducibility implies that \(Q\) is scalar. Since \(PV=VQ\), the operator \(P\) acts by the same scalar on every vector \((V\xi)x\) with \(\xi\in\HH\) and \(x\in M\). These vectors span a dense subspace.

In each case we choose a sequence of unit vectors \((\xi_n)_{n\ge1}\) with dense linear span. Then \(\eta=\sum_{n\ge1}2^{-n}\mu_{\xi_n}\) is a control measure of mass one. If an \(m\)-null set has positive \(\eta\)-measure, its saturation under the two countable groups is still \(m\)-null and has full \(\eta\)-measure by ergodicity. Otherwise \(\eta\ll m\). In this case \(\{d\eta/dm>0\}\) is invariant modulo \(m\)-null sets and hence \(m\)-conull by ergodicity of the product action. Thus \(\eta\sim m\).

When \(\eta\sim m\), we decompose the bimodule as a direct integral over \(m\). Normalizing the first nonzero member of a countable fundamental family in each nonzero fiber, we obtain a measurable unit section with spectral measure \(m\).
\end{proof}

For \(\K=L^2(M)\ot_D L^2(M)\), the joint spectral measure of \(1\ot_D1\) for the left and right actions of \(A\) is
\begin{equation}\label{pair-law}
 \Sigma=\int_Y\sigma_y\otimes\sigma_y\,d\nu(y).
\end{equation}
Indeed, by~\eqref{tensor-inner} and~\eqref{joint}, \(\langle f(1\ot_D1)h,1\ot_D1\rangle=\tau(E_D(f)E_D(h))\) for \(f,h\in A\). For the diagonal \(\Delta_X=\{(x,x):x\in X\}\) we have
\[
 \Sigma(\Delta_X)=\int_Y\int_X \sigma_y(\{x\})\,d\sigma_y(x)\,d\nu(y).
\]
In particular, \(\Sigma(\Delta_X)=0\) if and only if \(\sigma_y\) is nonatomic for \(\nu\)-almost every \(y\).

\begin{lem}\label{diagonal-criterion}
If \(\Sigma(\Delta_X)>0\), then \(D\) is unitarily conjugate to \(A\).
\end{lem}
\begin{proof}
We identify \(\K\) with \(L^2(\langle M,e_D\rangle,\operatorname{Tr})\) by \(x\ot_D y\mapsto x e_D y\), where \(\operatorname{Tr}(x e_D y)=\tau(xy)\) for \(x,y\in M\). The projection of \(1\ot_D1\) onto the spectral subspace of \(\Delta_X\) is a vector \(\xi\) with \(\|\xi\|^2=\Sigma(\Delta_X)>0\). The left and right actions of \(A\) coincide on \(P(\Delta_X)\K\), so \(u\xi u^*=\xi\) for every \(u\in\U(A)\). We regard \(\xi\) as a \(\operatorname{Tr}\)-measurable operator affiliated with \(\langle M,e_D\rangle\). Every spectral projection of \(|\xi|\) therefore commutes with \(A\). For some \(\eps>0\),
\[
 0\ne p=\one_{(\eps,\infty)}(|\xi|)\in A'\cap\langle M,e_D\rangle,
 \qquad \operatorname{Tr}(p)\le\eps^{-2}\|\xi\|^2.
\]
Thus \(A\prec_M D\) by Popa's intertwining criterion~\cite[Theorem~A.1]{popa}. Since \(A\) and \(D\) are Cartan subalgebras of \(M\), they are unitarily conjugate by~\cite[Lemma~2.8]{op}.
\end{proof}

\section{A coupling for the tensor length deformation}\label{sec:erase}

For \(0<s<1\), we consider independent random elements \(x\) and \(m=(m_i)_{i\in G}\) with laws \(\mu\) and \(\Prob_s\), respectively, where
\[
 \Omega_m=\{0,1\}^G,\qquad
 \Prob_s=\bigl((1-s)\delta_0+s\delta_1\bigr)^{\otimes G}.
\]
On \((Z,\zeta)=(X\times\Omega_m,\mu\otimes\Prob_s)\) the group \(G\) acts by the diagonal shift. For a point \(\ast\notin X_0\), the Bernoulli shift on
\[
 \mathcal T=(X_0\sqcup\{\ast\})^G,\qquad
 \vartheta=\bigl(s\mu_0+(1-s)\delta_\ast\bigr)^{\otimes G}
\]
is a factor of this action via the map \(\pi_{\mathcal T}:Z\to\mathcal T\) given by
\[
 \pi_{\mathcal T}(x,m)_i=
 \begin{cases}
 x_i,&m_i=1,\\
 \ast,&m_i=0.
 \end{cases}
\]
The map is \(G\)-equivariant and \((\pi_{\mathcal T})_*\zeta=\vartheta\). We identify \(L^\infty(\mathcal T,\vartheta)\) with its pullback to \(Z\). The projection \((x,m)\mapsto x\) similarly identifies \(A\) with a subalgebra of \(L^\infty(Z,\zeta)\). We thus have \(M,P\subset N\), where
\[
 N=L^\infty(Z,\zeta)\rtimes G,\qquad P=L^\infty(\mathcal T,\vartheta)\rtimes G.
\]
The vector \(e_s=1\ot_P1\) generates the cyclic \(M\)-\(M\) bimodule
\[
 \HH_s=\overline{\operatorname{span}}\{a e_s b:a,b\in M\}\subset L^2(N)\ot_P L^2(N).
\]
We suppress the dependence of \(\zeta,\vartheta,N,P\) on \(s\) and define \(\theta_s(a)=E_M(E_P(a))\) for \(a\in M\).

\begin{lem}\label{irreducible}
\textup{(i)} The map \(\theta_s\) is the tensor length deformation of \(M\)~\cite{ipv}. For \(a,b\in M\),
\begin{equation}\label{noise}
 \langle a e_s b,e_s\rangle=\tau(\theta_s(a)b),\qquad
 \|a e_s-e_s a\|^2=2\|a-E_P(a)\|_2^2\longrightarrow0\quad(s\uparrow1).
\end{equation}

\textup{(ii)} The cyclic \(M\)-\(M\) bimodule \(\HH_s\) is irreducible for \(0<s<1\).
\end{lem}
\begin{proof}
\textup{(i)} For a finite set \(F\subset G\), we consider an elementary tensor \(f=\bigotimes_{i\in G}h_i\) with \(h_i\in L^\infty(X_0)\), \(h_i=1\) off \(F\) and \(\int h_i\,d\mu_0=0\) for \(i\in F\). Integration over any coordinate \(i\in F\) with \(m_i=0\) annihilates \(f\). Thus for \(g\in G\),
\[
 E_P(fu_g)=\Bigl(\prod_{i\in F}m_i\Bigr)fu_g,\qquad
 \theta_s(fu_g)=s^{|F|}fu_g.
\]
By~\eqref{tensor-inner}, \(\langle a e_s b,e_s\rangle=\tau(E_P(a)b)=\tau(\theta_s(a)b)\). Taking \(b=a^*\) and using \(\tau(E_P(a)a^*)=\|E_P(a)\|_2^2\), we obtain the norm identity in~\eqref{noise}. The limit follows by density of the linear span of the \(fu_g\) in \(L^2(M)\).

\textup{(ii)} On \(X\times X=(X_0\times X_0)^G\), the joint spectral measure of \(e_s\) for the left and right actions of \(A\) is the self-coupling
\[
 \omega_s=\bigl(s\,\diag_*\mu_0+(1-s)\mu_0\ot\mu_0\bigr)^{\otimes G},
 \qquad \diag(z)=(z,z).
\]
The left and right vector states of \(e_s\) both equal \(\tau\). Since \(u_g e_s=e_s u_g\) for every \(g\in G\), the span of the vectors \(f e_s h u_g\) with \(f,h\in A\) and \(g\in G\) contains \(a e_s b\) for all finite Fourier sums \(a,b\). Approximating \(a\) and \(b\) successively in \(L^2(M)\) shows that this span is dense in \(\HH_s\). By~\eqref{noise} and conditioning on the retained coordinates,
\[
 \langle f e_s h u_g,f' e_s h' u_k\rangle
 =\one_{\{g=k\}}\int f(x_1)h(x_2)\overline{f'(x_1)h'(x_2)}\,d\omega_s.
\]
Thus \(f e_s h u_g\mapsto(f\ot h)\ot\delta_g\) identifies \(\HH_s\) with \(L^2(X\times X,\omega_s)\ot\ell^2(G)\).

Since the base is nontrivial, there exists a measurable \(E_0\subset X_0\) with \(a=\mu_0(E_0)\in(0,1)\). For \(i\in G\) we define \(b_i(x)=\one_{E_0}(x_i)\) and \(f_i=b_i-a\). We denote by \(L\) and \(R\) the left and right actions on \(\HH_s\) and by \(P_{1_G}\) the projection onto the \(1_G\)-summand. We claim that
\[
 L(f_i)R(f_i)\longrightarrow s a(1-a)P_{1_G}
 \quad\text{in the weak operator topology as }i\to\infty.
\]
Here \(i\to\infty\) means that \(i\) leaves every finite subset of \(G\). Since \(u_g f_i=f_{gi}u_g\), the operator on the \(g\)-summand is multiplication by \(f_i(x_1)f_{gi}(x_2)\). For any two cylinder functions on this summand, both indices eventually lie outside the finite set of coordinates on which these functions depend. The matrix coefficient then equals their inner product times the mean of the multiplier, which is \(s a(1-a)\) for \(g=1_G\) and zero otherwise. The asserted convergence follows by uniform boundedness and density.

Every bimodule endomorphism \(T\) therefore commutes with \(P_{1_G}\). Hence \(Te_s\) lies in the \(1_G\)-summand and satisfies \(u_g(Te_s)u_g^*=Te_s\) for every \(g\in G\). On this summand the action is the diagonal Bernoulli shift on \((X\times X,\omega_s)\), which is ergodic. Thus \(Te_s\in\mathbb C e_s\), and cyclicity of \(e_s\) implies that \(T\) is scalar.
\end{proof}

We denote by \(\iota_s\) the joint spectral measure of \(e_s\) for the two actions of \(D\), with the right coordinate first. Thus
\[
 \iota_s(B\times C)=\langle\one_C e_s\one_B,e_s\rangle,\qquad
 \iota_s(B\times Y)=\iota_s(Y\times B)=\nu(B).
\]
We use the total variation norm \(\|\eta\|_{\mathrm{TV}}=|\eta|(S)\) for a finite signed measure on \(S\), so \(\|\alpha-\beta\|_{\mathrm{TV}}=2\sup_B|\alpha(B)-\beta(B)|\) for probability measures, with the supremum over measurable sets.

\begin{lem}\label{near}
For every \(v\in\N_M(D)\),
\[
 \|(v\times v)_*\iota_s-\iota_s\|_{\mathrm{TV}}\longrightarrow0
 \qquad(s\uparrow1).
\]
\end{lem}
\begin{proof}
The spectral measure of \(v e_s v^*\) is \((v\times v)_*\iota_s\). Hence by~\eqref{noise},
\[
 \|(v\times v)_*\iota_s-\iota_s\|_{\mathrm{TV}}
 \le2\|v e_s v^*-e_s\|=2\|v e_s-e_s v\|\longrightarrow0.
\]
\end{proof}

\begin{prop}\label{dd}
For all \(s<1\) sufficiently close to one, the \(D\)-\(D\) spectral measure class of \(\HH_s\) is singular with respect to \(\nu\otimes\nu\).
\end{prop}

\begin{proof}
If the conclusion fails, then by Lemmas~\ref{irreducible}\textup{(ii)} and~\ref{fusion}\textup{(i)} we can choose \(s_j\uparrow1\) with \(\iota_{s_j}\ll\nu\otimes\nu\). The corresponding square roots of the densities are
\[
 \eta_j=\left(\frac{d\iota_{s_j}}{d(\nu\otimes\nu)}\right)^{1/2}\in
 L^2(D)\ot L^2(D).
\]
These are nonnegative unit vectors. Since both marginals of \(\iota_{s_j}\) equal \(\nu\),
\[
 \langle(d\ot1)\eta_j,\eta_j\rangle
 =\langle(1\ot d)\eta_j,\eta_j\rangle=\tau(d)
 \qquad(d\in D).
\]
For \(u\in\U(D)\), we obtain from~\eqref{noise}
\[
 \begin{aligned}
 \|(u\ot u^*)\eta_j-\eta_j\|_2^2
 &=\int_{Y\times Y}|u(y)-u(y')|^2\,d\iota_{s_j}(y,y')\\
 &=\|u e_{s_j}-e_{s_j}u\|^2\longrightarrow0.
 \end{aligned}
\]
For each \(v\in\N_M(D)\), we use \((\sqrt a-\sqrt b)^2\le |a-b|\) for \(a,b\ge0\) and Lemma~\ref{near} to obtain
\[
 \|(\Ad v\ot\Ad v)\eta_j-\eta_j\|_2^2
 \le\|(v\times v)_*\iota_{s_j}-\iota_{s_j}\|_{\mathrm{TV}}\longrightarrow0.
\]
We identify the conjugate algebra \(\overline D\) with \(D\) by \(\overline d\mapsto d^*\). The action \(\N_M(D)\curvearrowright D\) is therefore weakly compact in the sense of Ozawa and Popa~\cite[Definition~3.1]{op}.

We use the Bernoulli deformation \((\alpha_t,\beta)\) described in~\cite[Equation~(4.1) and the proof of Theorem~4.2]{ipv} on the tracial extension
\[
 M\subset\widetilde M=\bigl(L^\infty(X_0,\mu_0)*L(\mathbb Z)\bigr)^{\bar\otimes G}\rtimes G.
\]
The trace-preserving one-parameter group \((\alpha_t)_{t\in\mathbb R}\) satisfies \(\|\alpha_t(x)-x\|_2\to0\) as \(t\to0\) for \(x\in M\), and
\[
 \left.(E_M\circ\alpha_t)\right|_M=\theta_{s(t)},\qquad
 s(t)=\left(\frac{\sin(\pi t)}{\pi t}\right)^2\qquad(0<t<1).
\]
Since \(L^\infty(X_0,\mu_0)\) is amenable, \(L^2(\widetilde M)\ominus L^2(M)\) is weakly contained in the coarse \(M\)-bimodule by~\cite[Theorem~5.2]{marrakchi}. The involution \(\beta\) satisfies \(\beta|_M=\id_M\) and \(\beta\circ\alpha_t\circ\beta=\alpha_{-t}\). Hence for \(x\in M\) and \(t\in\mathbb R\),
\[
 \|\alpha_{2t}(x)-x\|_2
 =\|\alpha_t(x)-\beta(\alpha_t(x))\|_2
 \le2\|\alpha_t(x)-E_M(\alpha_t(x))\|_2.
\]

Since \(s(t)\) decreases continuously from \(1\) to \(0\) on \((0,1)\), there are \(t_j\downarrow0\) with \(s(t_j)=s_j\). The diffuse algebra \(D\) contains a Haar unitary \(w\). By~\eqref{noise}, for each \(j\) we have
\[
 \tau\bigl(\alpha_{t_j}(w^k)w^{-k}\bigr)
 =\int_{Y\times Y}\bigl(w(y')\overline{w(y)}\bigr)^k\,d\iota_{s_j}(y,y')
 \longrightarrow0\qquad(k\to\infty).
\]
Indeed, the map \((y,y')\mapsto w(y')\overline{w(y)}\) sends \(\nu\otimes\nu\) to Haar measure on \(\mathbb T\). The limit follows from \(\iota_{s_j}\ll\nu\otimes\nu\) and the Riemann--Lebesgue lemma. Thus for every \(j\),
\[
 \sup_{u\in\U(D)}\|\alpha_{t_j}(u)-u\|_2
 \ge\lim_{k\to\infty}\|\alpha_{t_j}(w^k)-w^k\|_2=\sqrt2.
\]
Since \(t_j\downarrow0\), convergence on the unit ball of \(D\) is not uniform. Moreover, \(\N_M(D)''=M\) is a factor, so \(\N_M(D)'\cap M=\mathbb C1\). Applying Fima's criterion~\cite[Theorem~2.1]{fima} to the weakly compact action \(\N_M(D)\curvearrowright D\), we conclude that \(M\) is amenable. This is impossible since \(M\) admits a trace-preserving conditional expectation onto the nonamenable subalgebra \(L(G)\).
\end{proof}

\section{Compression of a centered Bernoulli variable}\label{sec:compression}

To deduce the singularity of \(\sigma\) from Proposition~\ref{dd}, we first prove a compression estimate for a single centered Bernoulli variable.

In this estimate \(G\curvearrowright(\mathcal T,\vartheta)\) may be any pmp action of a countable group on a standard probability space. We consider the diagonal action on the product with the Bernoulli shift \(G\curvearrowright(X,\mu)=(X_0,\mu_0)^G\) and the inclusion
\[
 P=L^\infty(\mathcal T)\rtimes G\subset\widetilde N=\mathcal B\rtimes G,
 \qquad \mathcal B=L^\infty(\mathcal T\times X,\vartheta\otimes\mu).
\]
For a measurable set \(E_0\subset X_0\) with \(a=\mu_0(E_0)\in(0,1)\), we define \(b_i(x)=\one_{E_0}(x_i)\), \(i\in G\).

\begin{thm}\label{compression}
For any projection \(H\in L^\infty(\mathcal T)\) and every \(\eps>0\) there exists \(\delta>0\) with the following property. If \(p\in P\) is a projection with \(\tau(p)<\delta\) and \(\varphi\) is a normal positive functional on \(\widetilde N\) satisfying \(\varphi|_{\mathcal B}\le\tau|_{\mathcal B}\), then
\begin{equation}\label{cap}
                \varphi\bigl(H(b_{1_G}-a)\bigr)\le\eps+2\sqrt{\varphi(1-p)}.
\end{equation}
\end{thm}
\nopagebreak[4]
\begin{proof}
We may assume \(p\ne0\), since \(\|H(b_{1_G}-a)\|_\infty\le1\) and \(\varphi(1)\le1\). We use two bounded martingales. The first allows us to recover the independent Bernoulli coordinates, while a truncation in the second controls the compression by \(p\). In each corner with unit \(p\) we use the unnormalized trace and extend functions of operators by zero on \(1-p\).

\emph{Step 1. A trace estimate.} For \(\eta>0\), we use the functions
\[
 f(x)=\eta^{-1}\bigl(\tfrac{\pi}{2}+\arctan(x/\eta)\bigr),
 \qquad q(x)=f'(x)=(x^2+\eta^2)^{-1}.
\]
We have \(-xq(x)\le f(x)\), since \(f(x)+xq(x)\) increases from zero with derivative \(2\eta^2q(x)^2\). For self-adjoint \(L,U\) in the corner with \(\|U\|\le1\) and parameters \(0<\theta,\eta,h\le1\), we claim that
\begin{equation}\label{expansion}
\begin{aligned}
 &\tau(f(L+hU-\theta h^2p))-\tau(f(L))\\
 &\qquad\le h\tau(q(L)U)+h^2\tau\bigl(q(L)(Uf(L)U-\theta p)\bigr)
       +O(h^3\eta^{-4}).
\end{aligned}
\end{equation}
For \(L(t)=L+tU-\theta t^2p\) and \(g(t)=\tau(f(L(t)))\), cyclicity of the trace and polynomial approximation of \(f\) in \(C^1\) on a common spectral interval imply \(g'(t)=\tau(q(L(t))L'(t))\). Differentiating the inverse in the corner, we obtain
\[
 \left.\frac{d}{dt}q(L(t))\right|_{t=0}=-q(L)(LU+UL)q(L).
\]
The two terms involving \(LU\) and \(UL\) have equal traces after multiplication by \(U\), by cyclicity and \(Lq(L)=q(L)L\). Thus
\[
 \tfrac12 g''(0)
 =-\theta\tau(q(L))-\tau\bigl(q(L)U Lq(L)U\bigr)
 \le \tau\bigl(q(L)(Uf(L)U-\theta p)\bigr).
\]
For the inequality we used \(-Lq(L)\le f(L)\) and the positivity of the functional \(T\mapsto\tau(q(L)UTU)\). The two resolvents in
\[
 q(L(t))=\frac{(L(t)-i\eta p)^{-1}-(L(t)+i\eta p)^{-1}}{2i\eta}
\]
have norm at most \(\eta^{-1}\). Since \(\|L'(t)\|\le3\) and \(\|L''(t)\|\le2\) for \(0\le t\le h\), the first two derivatives of \(q(L(t))\) have norms \(O(\eta^{-3})\) and \(O(\eta^{-4})\), respectively. Thus \(\sup_{0\le t\le h}|g^{(3)}(t)|=O(\eta^{-4})\) uniformly in the corner. The estimate~\eqref{expansion} follows by Taylor's formula.

\smallskip
\emph{Step 2. Construction of the martingales.} For \(T\ge1\) and \(c_0,\theta>0\) satisfying \(c_*=c_0+\theta T<1\), we take \(h=\sqrt{T/n}\) and \(\eta=h^{1/5}\), where \(n>T\) is an integer. We enlarge \(\mathcal T\) by an independent family of Rademacher variables \((\varepsilon_{i,j})_{i\in G,\,1\le j\le n}\), with \(G\) acting by left translation on the first index. We denote the sign at the identity by \(d_j=\varepsilon_{1_G,j}\) and use the filtrations
\[
 \mathcal B_j=W^*(L^\infty(\mathcal T),\varepsilon_{i,k}:i\in G,\ 1\le k\le j),
 \qquad N_j=\mathcal B_j\rtimes G.
\]
Then \(N_0=P\), and for \(C\in N_j\) and \(j<n\),
\begin{equation}\label{eq:sign-expectation}
 E_{N_j}(d_{j+1})=0,\qquad
 E_{N_j}(d_{j+1} C d_{j+1})=E_{\mathcal B_j}(C).
\end{equation}
Indeed, for \(C=c u_g\) with \(c\in\mathcal B_j\), the second expectation is
\(c\,\EE[\varepsilon_{1_G,j+1}\varepsilon_{g,j+1}]u_g=\one_{\{g=1_G\}}c\).

We construct two martingales \(V_j,Z_j\in\mathcal B_j\) starting at \(V_0=Z_0=a\). At each step \(0\le j\le n\) we define
\[
 Y_j=H(Z_j-a),\qquad L_j=pY_j p-(c_0+\theta jh^2)p,\qquad
 w_j=E_{\mathcal B_j}(f(L_j)).
\]
For \(j<n\) and \(r(x)=x(1-x)\), the recursion is
\begin{equation}\label{increments}
\begin{aligned}
 V_{j+1}&=V_j+h r(V_j)d_{j+1},\\
 Z_{j+1}&=Z_j+h r(Z_j)\one_{\{w_j\le\theta\}}d_{j+1}.
\end{aligned}
\end{equation}
In particular, \(Z_{j+1}=Z_j\) on \(\{w_j>\theta\}\). Both martingales take values in \((0,1)\), since \(0<x\pm h r(x)<1\) for \(0<x<1\). Hence \(\|Y_j\|_\infty\le1\).

For \(R_j=H r(Z_j)\one_{\{w_j\le\theta\}}\), the operator \(U=pR_j d_{j+1} p\) is a self-adjoint contraction and \(L_{j+1}=L_j+hU-\theta h^2p\). Since \(p f(L_j)p=f(L_j)\) and \(R_j\) commutes with \(d_{j+1}\),
\[
 U f(L_j) U=pR_j\,d_{j+1}f(L_j)d_{j+1}\,R_j p.
\]
Thus by~\eqref{eq:sign-expectation},
\[
 E_{N_j}(U)=0,\qquad
 E_{N_j}(Uf(L_j)U)=pR_j w_j R_j p\le\theta p.
\]
Since \(q(L_j)\in pN_j p\) is positive and \(E_{N_j}\) preserves the trace, we have \(\tau(q(L_j)U)=0\) and
\[
 \tau\bigl(q(L_j)(Uf(L_j)U-\theta p)\bigr)
 =\tau\bigl(q(L_j)(E_{N_j}(Uf(L_j)U)-\theta p)\bigr)\le0.
\]
Summing~\eqref{expansion} and using \(nh^3\eta^{-4}=Th^{1/5}\to0\) and \(f(-c_0)\le1/c_0\), we obtain
\begin{equation}\label{tracebound}
 \max_{0\le j\le n}\tau(w_j)
 =\max_{0\le j\le n}\tau(f(L_j))\le\tau(p)/c_0+o(1).
\end{equation}
In particular, \(F_n=(L_n)_+\le p\) satisfies
\(\tau(F_n)\le(2\eta/\pi)\tau(f(L_n))\to0\), since \(f(x)\ge\pi/(2\eta)\) for \(x\ge0\).

\smallskip
\emph{Step 3. Comparison of the martingales.} By conditioning on \(\mathcal B_j\) in~\eqref{increments} and using the fact that \(r\) is \(1\)-Lipschitz on \([0,1]\), we obtain
\[
\begin{aligned}
 \|V_{j+1}-Z_{j+1}\|_2^2
 &=\|V_j-Z_j\|_2^2+h^2\|r(V_j)-r(Z_j)\one_{\{w_j\le\theta\}}\|_2^2\\
 &\le (1+h^2)\|V_j-Z_j\|_2^2+h^2\Prob(w_j>\theta).
\end{aligned}
\]
By Markov's inequality,~\eqref{tracebound} and \((1+h^2)^n\le e^T\),
\[
 \|V_n-Z_n\|_2^2\le \frac{Te^T}{\theta}\bigl(\tau(p)/c_0+o(1)\bigr).
\]
For \(v_j=\EE[r(V_j)]\), we have
\(v_{j+1}=v_j-h^2\EE[r(V_j)^2]\le v_j-h^2v_j^2\).
Thus \(v_{j+1}^{-1}\ge v_j^{-1}+h^2\) and \(v_n\le(4+T)^{-1}\).

\smallskip
\emph{Step 4. Coupling and passage to the limit.} For \(0\le v\le1\) we define the probability kernel
\[
 K_v=v\,\mu_0(\,\cdot\mid E_0)+(1-v)\,\mu_0(\,\cdot\mid E_0^c).
\]
On an extension of the probability space we sample \(x=(x_i)_{i\in G}\) according to
\[
 \Law(x\mid\mathcal B_n)=\bigotimes_{i\in G}K_{u_i V_n u_i^*}.
\]
This kernel is \(G\)-equivariant since conjugation by \(u_g\) sends \(u_i V_n u_i^*\) to \(u_{gi}V_n u_{gi}^*\). Each \(u_i V_n u_i^*\) depends only on the signs at \(i\), so the translates of \(V_n\) are mutually independent and independent of the \(\mathcal T\)-coordinate. The truncation in~\eqref{increments} need not preserve this property for \(Z_n\). Since \(\EE[V_n]=a\), we have \(\EE[K_{V_n}(B)]=K_a(B)=\mu_0(B)\) for every Borel \(B\subseteq X_0\). Integrating the product kernel on cylinder sets shows that \(x\) has law \(\mu\) and is independent of the \(\mathcal T\)-coordinate.

As \(K_v(E_0)=v\), we have
\[
 \EE[|b_{1_G}-V_n|\mid\mathcal B_n]=2V_n(1-V_n).
\]
Taking expectations and using \(Y_n=H(Z_n-a)\), we obtain
\[
 \|H(b_{1_G}-a)-Y_n\|_1\le 2v_n+\|V_n-Z_n\|_2.
\]

The coordinate projections onto \(\mathcal T\times X\) and \(\mathcal T\times\{-1,1\}^{G\times\{1,\ldots,n\}}\) are equivariant and measure preserving. They induce trace-preserving inclusions of \(\widetilde N\) and \(N_n\), respectively, into the crossed product of the joint action. These inclusions agree on \(P\). For \(f\) in the abelian algebra of the joint space and \(g\in G\), orthogonality of the Fourier summands implies
\[
 E_{\widetilde N}(fu_g)=E_{\mathcal B}(f)u_g.
\]
In particular, \(\widetilde\varphi_n=\varphi\circ E_{\widetilde N}\) is dominated by the trace on this abelian algebra.

We now let \(n\to\infty\) with \(T,c_0,\theta,p\) and \(\varphi\) held constant. Although the joint space depends on \(n\), in the original algebra \(\widetilde N\) we have
\[
 0\le E_{\widetilde N}(F_n)\le1,\qquad
 \tau\bigl(E_{\widetilde N}(F_n)\bigr)=\tau(F_n)\longrightarrow0.
\]
The density \(h_\varphi\in L^1(\widetilde N,\tau)_+\) of \(\varphi\) is independent of \(n\). For every \(R>0\),
\[
 0\le\widetilde\varphi_n(F_n)=\varphi\bigl(E_{\widetilde N}(F_n)\bigr)
 \le R\tau(F_n)+\tau\bigl(h_\varphi\one_{(R,\infty)}(h_\varphi)\bigr).
\]
We first let \(n\to\infty\) and then \(R\to\infty\). It follows that \(\widetilde\varphi_n(F_n)\to0\) for each \(\varphi\).
We apply the Cauchy--Schwarz inequality for \(\widetilde\varphi_n\) to the two terms in \(Y_n-pY_n p=(1-p)Y_n+pY_n(1-p)\). Since \(\|Y_n\|_\infty\le1\) and \(\widetilde\varphi_n(1)\le1\), each term contributes at most \(\sqrt{\varphi(1-p)}\) in absolute value. Using \(pY_n p\le c_*p+F_n\) and trace domination on the abelian algebra, we obtain
\[
 \varphi\bigl(H(b_{1_G}-a)\bigr)\le\|H(b_{1_G}-a)-Y_n\|_1+c_*+\widetilde\varphi_n(F_n)+2\sqrt{\varphi(1-p)}.
\]
The bounds on \(v_n\) and \(\|V_n-Z_n\|_2\) now imply
\[
 \varphi\bigl(H(b_{1_G}-a)\bigr)\le c_*+\frac{2}{4+T}
 +\sqrt{\frac{Te^T\tau(p)}{\theta c_0}}+2\sqrt{\varphi(1-p)}.
\]
Since the constants in this bound are independent of \(p\) and \(\varphi\), we can choose \(\delta\) uniformly. For \(0<\eps\le1\) we take \(T=8/\eps\), \(c_0=\theta T=\eps/8\) and \(\delta=\eps^4/(256T^2e^T)\). Then \(c_*+2/(4+T)<\eps/2\) and \(\sqrt{Te^T\delta/(\theta c_0)}=\eps/2\), proving~\eqref{cap}.
\end{proof}

We now apply the compression estimate~\eqref{cap} in the setting of Section~\ref{sec:erase}.

\begin{prop}\label{transfer}
Suppose that \(C\in\{A,D\}\) and that an \(M\)-\(C\) bimodule \(W\) contains a vector \(\xi_0\) with \(A\)-\(C\) spectral measure \(\mu\otimes m_C\). For every \(0<s<1\) there is a vector \(\xi\in\HH_s\ot_M W\) whose \(D\)-\(C\) spectral measure \(\mu_\xi\) satisfies
\[
                      \mu_\xi\not\perp\nu\otimes m_C.
\]
\end{prop}
\begin{proof}
For \(0<s<1\) and \((r,x)\in\mathcal T\times X\), we define
\[
 m_i=\one_{\{r_i\ne\ast\}},\qquad
 \widetilde x_i=
 \begin{cases}
 r_i,&m_i=1,\\
 x_i,&m_i=0.
 \end{cases}
\]
Conditionally on \(m\), the coordinates of \(\widetilde x\) are independent with common law \(\mu_0\). Thus \((r,x)\mapsto(\widetilde x,m)\) is a measure-preserving \(G\)-equivariant map to \((Z,\zeta)\), and \(\pi_{\mathcal T}(\widetilde x,m)=r\). By pullback, \(M,P\subset N\subset\widetilde N\), where \(N\) is the crossed product of Section~\ref{sec:erase} and \(A\) consists of functions of \(\widetilde x\). The conditional expectations onto \(P\) and \(M\) restrict to the original ones on \(N\).

For \(b=b_{1_G}(\widetilde x)\in A\) and \(H=\one_{\{m_{1_G}=0\}}\), the equality \(\widetilde x_{1_G}=x_{1_G}\) on \(\{m_{1_G}=0\}\) implies
\[
 H(b_{1_G}(x)-a)=H(b-a).
\]
We consider the joint spectral measure \(\mu_\xi\) of \(\xi=e_s\ot_M(b\xi_0)\) for the left action of \(D\) and the right action of \(C\). For a measurable set \(R\subset Z_C\) with \(m_C(R)>0\), we define a normal positive functional on \(\widetilde N\) by
\[
 \varphi_R(T)=\frac{\langle E_M(T)b\xi_0\one_R,b\xi_0\one_R\rangle}{m_C(R)}.
\]
For \(f\in\mathcal B\), we have \(E_M(f)=E_A(f)\) by the Fourier expansion. By the hypothesis on \(\xi_0\),
\[
 \varphi_R(f)=\tau(E_A(f)b)=\tau(fb).
\]
In particular, \(\varphi_R|_{\mathcal B}\le\tau|_{\mathcal B}\). Since \(m\) and \(\widetilde x\) are independent,
\[
 \varphi_R\bigl(H(b-a)\bigr)=c,\qquad c=a(1-a)(1-s)>0.
\]

For a measurable \(U\subset Y\) and \(d=\one_U\), we have
\[
 \mu_\xi(U\times R)
 =\langle \theta_s(d)b\xi_0\one_R,b\xi_0\one_R\rangle
 =m_C(R)\varphi_R(E_P(d)).
\]
Indeed, by~\eqref{noise} the map \(x\mapsto e_s x\) on \(M\) extends to a right \(M\)-linear isometry \(V:L^2(M)\to\HH_s\) satisfying
\[
 \langle dVx,Vy\rangle=\tau(y^*\theta_s(d)x)\qquad(x,y\in M).
\]
Thus \(V^*dV=\theta_s(d)=E_M(E_P(d))\). The first equality for \(\mu_\xi(U\times R)\) follows by tensoring \(V\) over \(M\) with \(W\), and the second by the definition of \(\varphi_R\).

Since \(c\) is independent of \(R\), we may use the same \(\delta>0\) in Theorem~\ref{compression} with \(\eps=c/2\) for every \(R\) of positive measure. If \(\nu(U)<\delta/2\), then \(p=\one_{[1/2,1]}(E_P(d))\) satisfies \(\tau(p)\le2\tau(d)<\delta\). By~\eqref{cap}, \(c\le c/2+2\sqrt{\varphi_R(1-p)}\). Since \(1-E_P(d)\ge(1-p)/2\), we obtain
\[
 \mu_\xi(U^c\times R)
 \ge\tfrac12 m_C(R)\varphi_R(1-p)
 \ge\frac{c^2}{32}m_C(R).
\]
The inequality also holds when \(m_C(R)=0\).

Every finite union of measurable rectangles has the form \(F=\bigcup_i U_i\times R_i\) for a finite measurable partition \((R_i)_i\) of \(Z_C\). If \((\nu\otimes m_C)(F)<\delta/4\), then \(\sum_{\nu(U_i)<\delta/2}m_C(R_i)>1/2\), whence \(\mu_\xi(F^c)\ge c^2/64\). If \(\mu_\xi\perp\nu\otimes m_C\), we could approximate a set of full \(\mu_\xi\)-measure and zero product measure by such unions in the measure \(\mu_\xi+\nu\otimes m_C\), contradicting this bound.
\end{proof}

\begin{cor}\label{singular}
The measure \(\sigma\) of~\eqref{joint} is singular with respect to \(\mu\otimes\nu\).
\end{cor}
\begin{proof}
If \(\sigma\not\perp\mu\otimes\nu\), then \(\lambda\not\perp\mu\otimes\nu\) by~\eqref{control}. Since \(M\) is a factor, \(L^2(M)\) is irreducible as an \(M\)-\(M\) bimodule. By Lemmas~\ref{invariants}\textup{(i)} and~\ref{fusion}\textup{(i)}, \(L^2(M)\) then contains a vector with joint spectral measure \(\mu\otimes\nu\). By Proposition~\ref{transfer} with \(W=L^2(M)\) and \(C=D\), for every \(0<s<1\) there is a vector in \(\HH_s\) whose \(D\)-\(D\) spectral measure is not singular with respect to \(\nu\otimes\nu\), contrary to Proposition~\ref{dd}.
\end{proof}

\section{Likelihood ratios on a regular tree}\label{sec:tree}

Throughout this section \(Z\) is an arbitrary standard Borel space and \(\pi\) is a probability measure on \(X\times Z\) with first marginal \(\mu\). We denote the product of its marginals by \(\pi^0=\mu\otimes\pi_Z\). We consider couplings of \(\pi\) with itself in which a prescribed shift of \(x\) corresponds, outside an event of small probability, to one of finitely many maps on \(Z\). When \(\|\pi-\pi^0\|_{\mathrm{TV}}\) is close to \(2\), we cover the sections of a set of large \(\pi\)-measure by cylinder sets and use these covers to estimate the number of returns.

\subsection{Likelihood ratios and coordinate overlaps}\label{sec:likelihood}
We consider a nonempty finite set \(J\subset G\) and a finite Borel partition of \(X_0\). For \(i\in J\), \(\xi_i\) denotes the index of the atom containing \(x_i\). For a Borel map \(c:Z\to\{1,\ldots,q\}\), the laws of \(\bigl((\xi_i)_{i\in J},c(z)\bigr)\) under \(\pi\) and \(\pi^0\) are denoted by \(P_1\) and \(Q_1\), respectively. After merging null atoms with atoms of positive measure and relabeling, we may assume that each label has positive marginal probability. Under \(Q_1\) the labels are independent, so \(Q_1\) has full support on the finite product space and \(P_1\ll Q_1\). For \(B>0\) and \(0<\delta<1/100\), we assume that
\begin{equation}\label{large}
                   P_1\!\left\{\frac{dP_1}{dQ_1}\ge 2e^B\right\}>1-\delta.
\end{equation}

On this finite product space we use the same notation for the coordinate maps \(\xi_i\) and \(c(z)\). For a total order \(i_1\prec\cdots\prec i_{|J|}\) on \(J\), we consider the filtration \(\mathcal F_k=\sigma(c(z),\xi_{i_1},\ldots,\xi_{i_k})\), with \(\mathcal F_0=\sigma(c(z))\). To bound the likelihood ratio, we use the mixture \(Q'=(1-\alpha)Q_1+\alpha P_1\), where \(\alpha=e^{-B}/2\). The likelihood ratios on \(\mathcal F_k\) satisfy
\[
 \ell_k=\frac{d(P_1|_{\mathcal F_k})}{d(Q_1|_{\mathcal F_k})},\qquad
 R_k=\frac{d(P_1|_{\mathcal F_k})}{d(Q'|_{\mathcal F_k})}
     =\frac{\ell_k}{1-\alpha+\alpha\ell_k}.
\]
The laws of \(c(z)\) coincide, so \(R_0=1\). We define \(\widetilde L_{i_k}=R_k/R_{k-1}\) when \(R_{k-1}>0\) and \(\widetilde L_{i_k}=1\) otherwise.

\begin{lem}\label{weights}
\textup{(i)} For every total order on \(J\),
\begin{equation}\label{oneletter}
 \EE_{Q_1}[\widetilde L_{i_k}\mid\mathcal F_{k-1}]\le1.
\end{equation}
Under \(P_1\) the factors are positive almost surely and satisfy
\[
 \prod_{i\in J}\widetilde L_i=R_{|J|}\le 2e^B,\qquad
 P_1\{R_{|J|}\ge e^B\}>1-\delta.
\]

\textup{(ii)} For a uniformly random order of \(J\) independent of the sample with law \(P_1\), the weights \(a_i=\EE[\log\widetilde L_i]\) satisfy
\[
 a_i\ge0,\qquad \sum_{i\in J}a_i\le B+1,\qquad
 \EE\left[\left(\sum_{i\in U}\log\widetilde L_i\right)_+\right]
 \le 1+\sum_{i\in U}a_i
\]
for every deterministic subset \(U\subseteq J\).
\end{lem}
\begin{proof}
\textup{(i)} Since \((\ell_k)\) is a \(Q_1\)-martingale and \(x\mapsto x/(1-\alpha+\alpha x)\) is increasing and concave for \(x\ge0\), \((R_k)\) is a \(Q_1\)-supermartingale. On \(\{R_{k-1}>0\}\) we divide by \(R_{k-1}\) to obtain~\eqref{oneletter}. On the remaining atoms of \(\mathcal F_{k-1}\) the factor is one by definition. Under \(P_1\) all \(R_k\) are positive almost surely, so the product telescopes to \(R_{|J|}\le\alpha^{-1}=2e^B\). On \(\{\ell_{|J|}\ge2e^B\}\) we have \(R_{|J|}\ge2e^B/(2-\alpha)>e^B\), and the probability bound follows from~\eqref{large}.

\textup{(ii)} For a given order \(\prec\), we denote the corresponding expectations by \(a_i(\prec)=\EE_{P_1}[\log\widetilde L_i]\). On each atom of \(\mathcal F_{k-1}\) of positive \(P_1\)-mass, \(\widetilde L_{i_k}\) is the ratio of the conditional probabilities of \(\xi_{i_k}\) under \(P_1\) and \(Q'\). Summing over labels of positive conditional \(P_1\)-probability, we obtain
\[
 \EE_{P_1}[\widetilde L_{i_k}^{-1}\mid\mathcal F_{k-1}]\le1.
\]
By Jensen's inequality, \(a_i(\prec)\ge0\) for each \(i\). Moreover, \(\sum_{i\in J}a_i(\prec)=\EE_{P_1}[\log R_{|J|}]\le B+\log2\). For \(S_U=\sum_{i\in U}\log\widetilde L_i\), we have \(\EE_{P_1}[e^{-S_U}]\le1\) by successive conditioning in reverse order. Since \((S_U)_-\le e^{-S_U}\),
\[
 \EE_{P_1}[(S_U)_+]=\sum_{i\in U}a_i(\prec)+\EE_{P_1}[(S_U)_-]
 \le\sum_{i\in U}a_i(\prec)+1.
\]
Averaging over all orders of \(J\), we obtain the stated inequalities.
\end{proof}

We now estimate the loss incurred when different translates of \(J\) overlap. On the infinite \(6\)-regular tree \(T_6\) rooted at \(o\), the outward edges carry independent labels \(s_{uw}\) with a common symmetric law \(m\) on \(G\). We use \(s_{wu}=s_{uw}^{-1}\), \(g_o=1_G\) and \(g_w=s_{uw}g_u\) along each edge \(u\to w\).

\begin{lem}\label{overlap}
For every \(\eps>0\) there exists a symmetric finitely supported probability measure \(m\) on \(G\) with the following property. For any finite \(J\subset G\) and any nonnegative weights \((a_i)_{i\in J}\), there are sets \(I_u\subseteq J\) such that the translates \(g_u^{-1}I_u\) are pairwise disjoint and
\[
         \EE\left[\sum_{i\in J\setminus I_u}a_i\right]\le\eps\sum_{i\in J}a_i
         \qquad\text{for every vertex }u.
\]
The choice depends measurably on the edge labels and is unchanged by rerooting.
\end{lem}
\begin{proof}
For a symmetric probability measure \(\gamma\) of full support, the top of the spectrum of \(T=\lambda_G(\gamma)\) in the left regular representation is less than one by nonamenability and Kesten's criterion~\cite{kesten}. Since \(T\) is self-adjoint and \(|\langle Tf,f\rangle|\le\langle T|f|,|f|\rangle\), we have \(\|T\|<1\). By continuity in \(\ell^1(G)\) we may approximate \(\gamma\) by a symmetric finitely supported probability measure with the same strict bound. We take a sufficiently high convolution power \(m\) so that \(r=\|\lambda_G(m)\|<1/5\) and \(6r/(1-5r)<\eps\).

For each vertex \(u\), we take
\[
 I_u=\{i\in J:a_i>a_j\ \text{whenever }w\ne u,\ j\in J,\ g_w^{-1}j=g_u^{-1}i\}.
\]
Thus a site shared by several translates is assigned to a vertex only if the corresponding weight is strictly maximal. With \(v\) as root the new positions are \(g_u g_v^{-1}\), so all sites are translated by \(g_v\) and the selection is unchanged.

Since \(m\) is symmetric, it suffices to estimate the loss at \(o\). We extend \(a_i\) by zero outside \(J\) and take \(\chi=(\sqrt{a_i})_{i\in G}\). For each \(i\in J\setminus I_o\) some \(w\ne o\) satisfies \(a_{g_w i}\ge a_i\). Since \(g_w\) has law \(m^{*j}\) at distance \(j\) from \(o\), we obtain
\[
\begin{aligned}
 \EE\left[\sum_{i\in J\setminus I_o}a_i\right]
 &\le\sum_{w\ne o}\EE\left[\sum_{i\in G}\sqrt{a_i a_{g_w i}}\right]\\
 &=\sum_{j\ge1}6\cdot5^{j-1}\langle\lambda_G(m)^j\chi,\chi\rangle
 \le\frac{6r}{1-5r}\|\chi\|_2^2.
\end{aligned}
\]
\end{proof}

\subsection{Couplings and cylinder covers}

For a finite symmetric set \(S\subset G\), an integer \(b\ge1\) and \(\delta>0\), we consider Borel maps \(\phi_{s,i}:Z\to Z\) indexed by \(s\in S\) and \(1\le i\le b\). For each \(s\in S\) we require a coupling of \((x,z)\) and \((x',z')\), both with law \(\pi\), and random indices \(I,I'\in\{1,\ldots,b\}\) such that on an event \(\mathcal E_s\) of probability greater than \(1-\delta\),
\begin{equation}\label{choice}
 x'=sx,\qquad z'=\phi_{s,I}(z),\qquad z=\phi_{s^{-1},I'}(z').
\end{equation}
For \(s^{-1}\) we use the transposed coupling with the same event and the indices interchanged. If \(s=s^{-1}\), we average the joint law with its transpose.

\begin{lem}\label{section-covers}
For every \(0<\delta<1/100\) there is a finite symmetric set \(S\subset G\) such that for each integer \(b\ge1\) the following holds with some \(\eta>0\) independent of \(Z\) and \(\pi\). If \(\pi\) admits the couplings in~\eqref{choice} for \(S,\delta,b\) and some measurable \(C\subset X\times Z\) satisfies
\[
                \pi(C)>1-\delta/2,\qquad \pi^0(C)<\eta,
\]
then there is a Borel set \(E\subset X\times Z\) with \(\pi(E)\ge1-15\delta\) and the following covering property. For some \(K\ge1\) and every integer \(n\ge1\), there exist a nonempty finite set \(J_n\subset G\) and a finite family \(\mathcal W_n\) of Borel cylinder sets in \(X\) depending only on the coordinates in \(J_n\). For every \(z\in Z\), some \(W\in\mathcal W_n\) contains \(E_z=\{x:(x,z)\in E\}\), and
\begin{equation}\label{cover-bounds}
 |J_n|+\log|\mathcal W_n|\le K(1+n)^K,\qquad
 \max_{W\in\mathcal W_n}\mu(W)\le e^{-n}.
\end{equation}
In particular, \(\pi^0(E)=0\).
\end{lem}
\begin{proof}
\emph{Step 1. The one-vertex estimate.} For \(m\) as in Lemma~\ref{overlap} with \(\eps=\delta/16\), we take \(S=\supp m\). Given \(b\), we choose
\[
 B>\max\{8/\delta,\,2(4+\log(2^6 b))\},\qquad \eta=\delta e^{-B}/4.
\]
We approximate \(C\) in \(\pi+\pi^0\) by finite unions of rectangles depending on \(z\) and finitely many coordinates of \(x\). The two inequalities are strict, so they still hold for a suitable event \(C_0\) in the finite label space of Subsection~\ref{sec:likelihood}. Hence~\eqref{large} holds since
\[
 P_1\!\left\{\frac{dP_1}{dQ_1}<2e^B\right\}\le P_1(C_0^c)+2e^B Q_1(C_0)<\delta.
\]

For the weights in Lemma~\ref{weights}\textup{(ii)} we take \(I_u\) as in Lemma~\ref{overlap}. Independently of the edge labels, we sample i.i.d.\ uniform marks \((\zeta_h)_{h\in G}\) on \([0,1]\). The labels and marks form the environment. The marks are almost surely distinct. At \(u\), the factors \(\widetilde L_{u,i}(x,z)\) are computed in increasing order of \(\zeta_{g_u^{-1}i}\). We consider the random Borel set
\[
 F_u=\left\{(x,z)\in X\times Z:\prod_{i\in I_u}\widetilde L_{u,i}(x,z)\ge e^{B/2}\right\}.
\]

For a sample \((x,z)\) with law \(\pi\) independent of the environment, the order of \(J\) is uniform conditionally on the edge labels, which determine \(I_u\). We apply Lemma~\ref{weights}\textup{(ii)} conditionally on these labels and then average using Lemma~\ref{overlap}. By Markov's inequality,
\[
 \Prob\Bigl(\sum_{i\in J\setminus I_u}\log\widetilde L_{u,i}>B/2\Bigr)
 \le \frac2B\bigl(1+\delta(B+1)/16\bigr)<\delta.
\]
Since the full product is at least \(e^B\) with probability greater than \(1-\delta\) by Lemma~\ref{weights}\textup{(i)}, we have \(\Prob((x,z)\in F_u)=\EE[\pi(F_u)]>1-2\delta\).

\smallskip
\emph{Step 2. Invariant percolation.} For \(s\in S\), we denote by \(\Law_s\) the distribution under the coupling in~\eqref{choice}. With \(r=(x,z)\) and \(r'=(x',z')\), the conditional law of \((r',I,I',\one_{\mathcal E_s})\) given \(r\) is a probability kernel \(K_s(r,\cdot)\). By the convention for inverse labels,
\[
 \Law_s(r,r',I,I',\one_{\mathcal E_s})
 =\Law_{s^{-1}}(r',r,I',I,\one_{\mathcal E_{s^{-1}}}).
\]
Conditionally on the environment, we sample \(r_o\) with law \(\pi\). Given the preceding levels, we sample independently along the edges \(u\to w\) to the next level using \(K_{s_{uw}}(r_u,\cdot)\). By the Ionescu--Tulcea extension theorem~\cite[Proposition~2]{art}, these kernels determine a probability law on the whole tree. Since both marginals of each coupling are \(\pi\), the conditional law of \(r_u\) given the environment is \(\pi\) at every vertex \(u\). On a finite subtree containing \(o\), moving the root to a neighbor changes only the initial measure and the kernel on that edge. By the preceding identity, the joint law is unchanged when the two indices on the reversed edge are interchanged and the indicator is retained.

We retain all vertices. An edge \(\{u,w\}\) is retained precisely when its indicator equals one and \(r_u\in F_u\), \(r_w\in F_w\). The resulting subgraph \(\mathcal G\) is invariant in law under tree automorphisms. Root-preserving automorphisms merely permute branches. Rerooting at \(v\) preserves the label law by symmetry of \(m\) and replaces \(g_u\) by \(g'_u=g_ug_v^{-1}\). Given the labels, \(\zeta'_h=\zeta_{g_v^{-1}h}\) reindexes the marks without changing their law. By Lemma~\ref{overlap}, rerooting preserves \(I_u\). It also preserves the order of \(J\) at \(u\) because \(\zeta'_{(g'_u)^{-1}i}=\zeta_{g_u^{-1}i}\). Thus each \(F_u\) is unchanged.

By~\eqref{choice}, Step~1 and the union bound, each edge is absent with probability less than \(\delta+2(2\delta)=5\delta\). Hence \(\EE[\deg_{\mathcal G}(o)]>6(1-5\delta)>4\). The left translations of the free group \(\mathbb F_3\) on its Cayley graph \(T_6\) form a closed transitive unimodular group. The supremum of the average degrees of finite subgraphs of \(T_6\) is \(2\). We apply the invariant percolation estimate of Benjamini, Lyons and Schramm~\cite[Theorem~3.2, its proof and Remark~3.3, (3.5)]{bls} with \(h=1\) and \(\Prob(o\in\mathcal G)=1\). On an extension of the probability space there is a random subgraph \(\mathcal G'\subseteq\mathcal G\) whose edge isoperimetric constant is at least one whenever \(\mathcal G'\) is nonempty. Moreover,
\[
 \Prob(o\in\mathcal G')\ge\frac{\EE[\deg_{\mathcal G}(o)]-4}{6-4}>1-15\delta.
\]
On this event, each ball about \(o\) in \(\mathcal G'\) has at least as many boundary edges as vertices. Their exterior endpoints are distinct in a tree, so \(|B_{\mathcal G'}(o,\ell)|\ge2^\ell\) by induction.

\smallskip
\emph{Step 3. Cylinder covers.} For \(n\ge1\) and \(z\in Z\), we define \(W_{n,z}\subseteq X\) as follows. With \(\ell=\lceil\log_2 n\rceil\), we consider the \(n\)-vertex subtrees of \(B_{T_6}(o,\ell)\) containing \(o\). A point \(x\) belongs to \(W_{n,z}\) if on one such subtree there exist pairs \((x_u,z_u)\in F_u\) with \((x_o,z_o)=(x,z)\) and
\[
 (x_w,z_w)=(s_{uw}x_u,\phi_{s_{uw},i}(z_u)),\qquad 1\le i\le b,
\]
for some choice of indices on the outward edges. These finite tests are Borel in the environment and \((x,z)\). For \(E=\bigcap_{n\ge1}\{(x,z):x\in W_{n,z}\}\), the event \(\{o\in\mathcal G'\}\) implies \(r_o\in E\). Indeed, the component of \(o\) in \(\mathcal G'\) contains at least \(n\) vertices within distance \(\ell\) of \(o\). Its first \(n\) vertices in breadth-first order form such a subtree, with the pairs and indices sampled in Step~2. Consequently,
\[
 \EE[\pi(E)]=\Prob(r_o\in E)\ge\Prob(o\in\mathcal G')>1-15\delta.
\]
We choose one environment with distinct marks and \(\pi(E)\ge1-15\delta\).

For a given \(z\), we consider a subtree \(T\) as above and an assignment of indices to its edges. At each \(u\in V(T)\) we have \(x_u=g_ux\), and \(z_u\) is determined by \(z\), the edge labels and the assigned indices. By Lemma~\ref{overlap} the sites \(g_u^{-1}i\) with \(u\in V(T)\) and \(i\in I_u\) are pairwise distinct. We integrate the coordinates at these sites in decreasing order of their marks. At the step corresponding to \(h=g_u^{-1}i\), the factor \(\widetilde L_{u,i}(g_ux,z_u)\) depends only on \(x_h=(g_ux)_i\) and coordinates with smaller marks. The other remaining factors do not depend on \(x_h\). Since \(Q_1\) has full support,~\eqref{oneletter} holds for every value of \(c(z_u)\) and every configuration of preceding labels. Thus, with the other coordinates held constant,
\[
 \int_{X_0}\widetilde L_{u,i}(g_ux,z_u)\,d\mu_0(x_h)\le1.
\]
By successive integration,
\[
 \EE_\mu\left[\prod_{u\in V(T)}\prod_{i\in I_u}
        \widetilde L_{u,i}(g_ux,z_u)\right]\le1.
\]
If \((x_u,z_u)\in F_u\) at every vertex of the subtree, the product is at least \(e^{Bn/2}\). Recording child sets in breadth-first order, we count at most \(2^{6n}b^{n-1}\) choices of subtree and indices. By Markov's inequality and the union bound,
\[
 \mu(W_{n,z})\le(2^6 b)^n e^{-Bn/2}\le e^{-4n}.
\]
For \(J_n=\bigcup_{\operatorname{dist}(o,u)\le\ell}g_u^{-1}J\) and \(\mathcal W_n=\{W_{n,z}:z\in Z\}\), we have
\[
 |J_n|\le2\cdot5^\ell|J|,\qquad \log|\mathcal W_n|\le2(5b)^\ell\log q.
\]
Indeed, the ball in \(T_6\) has at most \(2\cdot5^\ell\) vertices, each with at most \(b^\ell\) index sequences along its path from \(o\). The corresponding labels \(c(z_u)\) determine \(W_{n,z}\) as a cylinder on \(J_n\). Since \(2^\ell<2n\), the bounds in~\eqref{cover-bounds} hold with \(K\) depending only on \(|J|,q,b\). Finally, \(\mu(E_z)=0\) for every \(z\), so \(\pi^0(E)=0\).
\end{proof}

\begin{lem}\label{uniform-returns}
Suppose that the sections of a Borel set \(E\subset X\times Z\) satisfy the covering condition of Lemma~\ref{section-covers} with constant \(K\). Then there is a constant \(K'\) depending only on \(K\) such that
\begin{equation}\label{uniform-return}
   \int_{X\times Z}\sum_{t\in V}\one_E(t^{-1}x,z)\,d\kappa(x,z)
       \le K'(1+\log|V|)^{K'}
\end{equation}
for every nonempty finite \(V\subset G\) and every probability measure \(\kappa\) on \(X\times Z\) with first marginal \(\mu\).
\end{lem}
\begin{proof}
With \(n=\max\{1,\lceil\log|V|\rceil\}\), we choose \(J_n\) and \(\mathcal W_n\) as in Lemma~\ref{section-covers}. For \(W\in\mathcal W_n\), each summand of \(N_W(x)=\sum_{t\in V}\one_W(t^{-1}x)\) depends only on the coordinates in \(tJ_n\). Each \(h\in G\) belongs to at most \(m_n=|J_n|\) of these sets, since \(h=ti\) implies \(t=hi^{-1}\). We apply Finner's inequality~\cite{finner} with exponent \(m_n\) to each factor \(\exp(\one_W(t^{-1}x)/m_n)\). The sum of the reciprocal exponents at each coordinate is at most one. By~\eqref{cover-bounds},
\[
 \int_X e^{N_W/m_n}\,d\mu
 \le \bigl(1+(e-1)\mu(W)\bigr)^{|V|/m_n}
 \le \exp\left(\frac{(e-1)|V|e^{-n}}{m_n}\right).
\]
For each \(z\), some \(W\in\mathcal W_n\) contains \(E_z\). Thus
\[
 \sum_{t\in V}\one_E(t^{-1}x,z)\le\max_{W\in\mathcal W_n}N_W(x).
\]
Since \(\kappa_X=\mu\), we obtain by Jensen's inequality
\[
\begin{aligned}
 \int\sum_{t\in V}\one_E(t^{-1}x,z)\,d\kappa
 &\le m_n\log\left(\sum_{W\in\mathcal W_n}\int_X e^{N_W/m_n}\,d\mu\right)\\
 &\le m_n\log|\mathcal W_n|+(e-1)|V|e^{-n}\\
 &\le K^2(1+n)^{2K}+e-1.
\end{aligned}
\]
Here \(|V|\le e^n\) and \(1+n\le2(1+\log|V|)\), so~\eqref{uniform-return} follows.
\end{proof}

\begin{prop}\label{finite}
We consider probability measures \(\pi_j\) on \(X\times Z_j\) with first marginal \(\mu\), where each \(Z_j\) is a standard Borel space and \(\pi_j\ll\pi_j^0=\mu\otimes(\pi_j)_{Z_j}\). For every finite symmetric \(S\subset G\) and every \(\delta>0\), we assume that there are integers \(b,j_0\ge1\) such that \(\pi_j\) admits the couplings in~\eqref{choice} for \(S,\delta,b\) whenever \(j\ge j_0\). The maps \(\phi_{s,i}\) may depend on \(j\). Then
\begin{equation}\label{tv-bound}
 \limsup_{j\to\infty}\|\pi_j-\pi_j^0\|_{\mathrm{TV}}<2.
\end{equation}
Suppose in addition that \(\Psi_j:X\times Z_j\to T\) are measurable maps into a common measurable space. If the pushforwards of \(\pi_j\) and \(\pi_j^0\) under \(\Psi_j\) converge on a generating algebra to probability measures \(\alpha\) and \(\beta\) respectively, then
\begin{equation}\label{tv-limit}
 \|\alpha-\beta\|_{\mathrm{TV}}
 \le\limsup_{j\to\infty}\|\pi_j-\pi_j^0\|_{\mathrm{TV}}<2,
 \qquad \alpha\not\perp\beta.
\end{equation}
\end{prop}
\begin{proof}
For \(0<\delta<1/100\) we choose \(S\) as in Lemma~\ref{section-covers} and then \(b,j_0\) by the coupling hypothesis. The corresponding \(\eta>0\) is independent of \(j\ge j_0\). If \(\pi_j(C)>1-\delta/2\) and \(\pi_j^0(C)<\eta\) for some \(j\ge j_0\) and some measurable \(C\), then by Lemma~\ref{section-covers} there would exist a Borel set \(E\) with \(\pi_j(E)\ge1-15\delta>0\) and \(\pi_j^0(E)=0\), contrary to \(\pi_j\ll\pi_j^0\). Thus \(\pi_j(C)-\pi_j^0(C)\le1-\min\{\delta/2,\eta\}\) for every \(C\). Applying the same bound to \(C^c\), we obtain
\[
             \|\pi_j-\pi_j^0\|_{\mathrm{TV}}\le2(1-\min\{\delta/2,\eta\})
             \qquad(j\ge j_0),
\]
which proves~\eqref{tv-bound}.

For every \(B\) in the generating algebra,
\[
 2|\alpha(B)-\beta(B)|
 =\lim_j 2|\pi_j(\Psi_j^{-1}B)-\pi_j^0(\Psi_j^{-1}B)|
 \le\limsup_j\|\pi_j-\pi_j^0\|_{\mathrm{TV}}.
\]
By approximation in \(\alpha+\beta\), the inequality holds for all measurable \(B\). Hence~\eqref{tv-limit} follows from~\eqref{tv-bound}, since \(\|\alpha-\beta\|_{\mathrm{TV}}=2\) whenever \(\alpha\perp\beta\).
\end{proof}

\section{Return bounds and weighted orbit averages}\label{sec:averages}

We transfer the return bound of Lemma~\ref{uniform-returns} to a set of full measure for a suitable probability measure \(\rho\ll\lambda\) with \(\rho_Y=\nu\). This bound controls the normalizing sums in the weighted orbit averages.

\begin{lem}\label{reference-measure}
There exist a probability measure \(\rho\ll\lambda\) with \(\rho_Y=\nu\), a Borel set \(E'\subset\Omega\) with \(\rho(E')=1\) and a constant \(C>0\) such that for every nonempty finite \(V\subset G\),
\begin{equation}\label{return}
 \int_\Omega\sum_{t\in V}\one_{E'}(T_{t^{-1}}\omega)\,d\rho(\omega)
 \le C(1+\log|V|)^C.
\end{equation}
\end{lem}
\begin{proof}
For \(0<\delta<1/100\) we choose \(S\) as in Lemma~\ref{section-covers}. Since \(S\) is finite, there is a finite symmetric set \(F\subset\Gamma\) with \(\Prob(v\in F)>1-\delta\) in the coupling of Corollary~\ref{rootcoupling} for each \(s\in S\). On this event we have~\eqref{choice} with the maps \(y\mapsto vy\), \(v\in F\). By Corollary~\ref{singular}, some Borel set has full \(\sigma\)-measure and zero \((\mu\otimes\nu)\)-measure. We may therefore apply Lemma~\ref{section-covers} with \(b=|F|\) and \(\pi=\sigma\) to obtain a Borel set \(E\subset\Omega\) with \(\sigma(E)\ge1-15\delta>3/4\) whose sections satisfy the covering condition. By Lemma~\ref{uniform-returns} with \(\kappa=\sigma\), there exists \(K>0\) such that
\[
 \int_\Omega\sum_{t\in V}\one_E(T_{t^{-1}}\omega)\,d\sigma(\omega)
 \le K(1+\log|V|)^K
\]
for every nonempty finite \(V\subset G\).

For \(E_y=\{x:(x,y)\in E\}\), we define \(S_0=\{y:\sigma_y(E_y)\ge1/2\}\). Since \(\nu(S_0^c)\le 2\sigma(E^c)<1/2\) and \(\nu\) is nonatomic, there exists a Borel set \(B\subset S_0\) with \(\nu(B)=\nu(S_0^c)\). The orbit equivalence relation of \(\Gamma\curvearrowright Y\) is ergodic and measure preserving. By~\cite[Lemma~7.10]{km}, there is a measure-preserving Borel bijection between conull Borel subsets of \(S_0^c\) and \(B\) whose graph is contained in this relation. We extend it by the identity on \(S_0\) and send the remaining points to a single point of \(S_0\). The resulting Borel map \(\gamma:Y\to S_0\) satisfies \(\gamma_*\nu=(\one_{S_0}+\one_B)\nu\le2\nu\). We now define
\begin{equation}\label{reference}
 \rho_y=\frac{\sigma_{\gamma(y)}|_{E_{\gamma(y)}}}{\sigma_{\gamma(y)}(E_{\gamma(y)})},
 \qquad \rho(dx,dy)=\rho_y(dx)\nu(dy),\qquad
 \widehat\gamma(x,y)=(x,\gamma(y)),\quad E'=\widehat\gamma^{-1}(E).
\end{equation}
We have \(\gamma_*\nu\ll\nu\) and \(\gamma(y)\in\Gamma y\) almost everywhere. By~\eqref{reference} and Lemma~\ref{invariants}\textup{(i)}, \(\rho_y\ll\sigma_{\gamma(y)}\ll\lambda_{\gamma(y)}\sim\lambda_y\) for \(\nu\)-almost every \(y\). Thus \(\rho\ll\lambda\). By construction, \(\rho_Y=\nu\) and \(\rho(E')=1\). For every nonnegative Borel function \(F\) on \(\Omega\),
\[
 \int F\,d(\widehat\gamma_*\rho)
 =\int_Y\frac{\int_{E_y}F(x,y)\,d\sigma_y(x)}{\sigma_y(E_y)}\,d(\gamma_*\nu)(y)
 \le4\int_E F\,d\sigma,
\]
where the quotient is evaluated on \(S_0\), a set of full \(\gamma_*\nu\)-measure.
Since \(\widehat\gamma\) commutes with every \(T_t\) and \(E'=\widehat\gamma^{-1}(E)\), we obtain~\eqref{return} with \(C=4K\) by applying this inequality to \(F(\omega)=\sum_{t\in V}\one_E(T_{t^{-1}}\omega)\).
\end{proof}

We apply the construction of Gheysens and Monod~\cite[Proposition~5]{gm} to \(G\) with the trivial compact open subgroup. We obtain a proper length function \(\ell:G\to\mathbb N_0\) vanishing only at \(1_G\) such that for some \(c>0\) we have
\[
 V_n=\{t\in G:\ell(t)\le n\},\qquad |V_n|\le e^{cn}\quad(n\ge1).
\]
With \(\rho\) and \(E'\) as in Lemma~\ref{reference-measure}, we consider for \(n\ge1\) the weights \(\psi_n(t)=e^{-\ell(t)/n}\). By the triangle inequality,
\begin{equation}\label{weights-shift}
 e^{-(\ell(a)+\ell(b))/n}\le\frac{\psi_n(atb)}{\psi_n(t)}
 \le e^{(\ell(a)+\ell(b))/n}\qquad(a,b,t\in G).
\end{equation}
For \(0\le\xi\le\rho\) we use the notation
\[
 f_t^\xi=\frac{d\bigl((T_t)_*\xi\bigr)}{d\lambda},\qquad
 S_n^\xi=\sum_{t\in G}\psi_n(t)f_t^\xi,\qquad
 f_t=f_t^\rho,\quad S_n=S_n^\rho.
\]

\begin{lem}\label{weighted-densities}
Every probability mixture of the translates \((T_t)_*\rho\) with strictly positive weights is equivalent to \(\lambda\). For each \(n\ge1\) we have \(0<S_n<\infty\) \(\lambda\)-almost everywhere, and there exist constants \(C',C_0>0\) such that
\begin{equation}\label{growth}
 \EE_\rho\left[\frac{S_n}{f_{1_G}}\right]\le C'n^{C_0}
 \qquad\text{for all sufficiently large }n.
\end{equation}
\end{lem}
\begin{proof}
By Lemma~\ref{invariants}\textup{(i)} and the Radon--Nikodym chain rule, for \(a,t\in G\) we have
\begin{equation}\label{density-shift}
 f_t(T_a\omega)=J_a(\omega)f_{a^{-1}t}(\omega),\qquad
 J_a(\omega)=\frac{d\bigl((T_a)_*\lambda\bigr)}{d\lambda}(T_a\omega).
\end{equation}
Since \(0<J_a<\infty\) almost everywhere, the union \(\bigcup_{t\in G}\{f_t>0\}\) is \(T\)-invariant modulo \(\lambda\)-null sets. It has full \(\rho\)-measure and is therefore \(\lambda\)-conull by Lemma~\ref{invariants}\textup{(ii)} and \(\rho_Y=\lambda_Y=\nu\). This proves the assertion about mixtures and the positivity of \(S_n\).

Since \(V_n\) is symmetric and \(|V_n|\le e^{cn}\), we deduce from~\eqref{return} that for some \(C_0>0\) and all sufficiently large \(n\),
\[
 \int_\Omega\sum_{t\in V_n}\one_{E'}(T_t\omega)\,d\rho(\omega)
 \le C(1+\log|V_n|)^C\le n^{C_0}.
\]
Since \(d\rho=f_{1_G}\,d\lambda\) and \(\rho(E')=1\), the set \(\{f_{1_G}>0\}\) has full \(\rho\)-measure and is contained in \(E'\) modulo \(\lambda\)-null sets. Summing over \(jn\le\ell(t)<(j+1)n\), we obtain
\[
\begin{aligned}
 \EE_\rho\left[\frac{S_n}{f_{1_G}}\right]
 &=\int_{\{f_{1_G}>0\}} S_n\,d\lambda
 \le\sum_{j\ge0}e^{-j}\int\sum_{t\in V_{(j+1)n}}\one_{E'}(T_t\omega)\,d\rho(\omega)\\
 &\le n^{C_0}\sum_{j\ge0}e^{-j}(j+1)^{C_0}.
\end{aligned}
\]
Thus~\eqref{growth} holds and, by monotonicity in \(n\), each \(S_n\) is finite \(\rho\)-almost everywhere. For \(a\in G\), we obtain from~\eqref{density-shift} and~\eqref{weights-shift}
\[
 e^{-\ell(a)/n} J_a(\omega) S_n(\omega)\le S_n(T_a\omega)
 \le e^{\ell(a)/n} J_a(\omega) S_n(\omega).
\]
Hence \(S_n\) is finite almost everywhere for every translate of \(\rho\), and therefore for \(\lambda\).
\end{proof}

\begin{lem}\label{scales}
There are integers \(n_j\uparrow\infty\) such that
\begin{equation}\label{tail}
 \lim_{\delta\downarrow0}\,\sup_{j\ge1}\,
 \sup_{\substack{0\le\xi\le\rho\\\xi(\Omega)\le\delta}}
 \int\frac{S_{n_j}^\xi}{S_{n_j}}\,d\rho=0.
\end{equation}
\end{lem}
\begin{proof}
Since \(S_1\ge f_{1_G}\), we obtain from Jensen's inequality and~\eqref{growth}
\[
 \sum_{k=0}^{m-1}\EE_\rho\left[\log\frac{S_{2^{k+1}}}{S_{2^k}}\right]
 \le\log\left(\EE_\rho\left[\frac{S_{2^m}}{f_{1_G}}\right]\right)=O(m).
\]
Since the summands are nonnegative, there exist \(C_1<\infty\) and integers \(k_j\uparrow\infty\) such that \(\EE_\rho[\log(S_{2n_j}/S_{n_j})]\le C_1\) for \(n_j=2^{k_j}\).

By~\eqref{density-shift} and~\eqref{weights-shift},
\[
 f_{1_G}(T_t\omega)=J_t(\omega)f_{t^{-1}}(\omega),\qquad
 S_{2n}(T_t\omega)\ge \psi_{2n}(t)J_t(\omega)S_{2n}(\omega).
\]
Using \(d\rho=f_{1_G}\,d\lambda\), we change variables and cancel \(J_t\) to obtain
\[
 \begin{aligned}
 \int\frac{f_t^\xi}{S_{2n}}\,d\rho
 &=\int\frac{f_{1_G}}{S_{2n}}\,d\bigl((T_t)_*\xi\bigr)
 =\int\frac{f_{1_G}(T_t\omega)}{S_{2n}(T_t\omega)}\,d\xi(\omega)\\
 &\le\frac{1}{\psi_{2n}(t)}\int\frac{f_{t^{-1}}}{S_{2n}}\,d\xi.
 \end{aligned}
\]
Multiplying by \(\psi_n(t)=\psi_{2n}(t)^2\) and summing over \(t\), we obtain by symmetry
\[
 \int\frac{S_n^\xi}{S_{2n}}\,d\rho
 \le \int\frac{\sum_{t\in G}\psi_{2n}(t^{-1})f_{t^{-1}}}{S_{2n}}\,d\xi
 =\xi(\Omega).
\]
For \(0\le\xi\le\rho\), \(K>1\) and \(n=n_j\), we use \(S_n^\xi\le S_n\) and Markov's inequality to obtain
\[
 \int\frac{S_n^\xi}{S_n}\,d\rho
 \le\rho\{S_{2n}>K S_n\}+K\xi(\Omega)
 \le\frac{C_1}{\log K}+K\xi(\Omega).
\]
This proves~\eqref{tail} by first choosing \(K\) large and then \(\delta\) small.
\end{proof}

From now on \(n\) tends to infinity along the sequence in Lemma~\ref{scales}. This sequence is independent of the test function below. By Lemma~\ref{weighted-densities}, we can define a probability kernel \(q_n\) from \(\Omega\) to \(G\) by the formula
\begin{equation}\label{sampling-kernel}
 q_n(\omega,t)=\frac{\psi_n(t)f_t(\omega)}{S_n(\omega)}\qquad(t\in G)
\end{equation}
for \(\lambda\)-almost every \(\omega\).

\begin{lem}\label{average}
For every bounded Borel function \(F\) on \(\Omega\), we have
\begin{equation}\label{avg}
 (A_n F)(\omega):=\sum_{t\in G}q_n(\omega,t)F(T_{t^{-1}}\omega)
 \longrightarrow\int_X F(x',y)\,d\rho_y(x')
 \quad\text{in \(\lambda\)-probability},
\end{equation}
where \(\omega=(x,y)\) and \(\rho_y\) is defined in~\eqref{reference}. The convergence also holds in \(L^1(\zeta)\) for every finite positive measure \(\zeta\ll\lambda\).
\end{lem}
\begin{proof}
Since \(\pr_Y\circ T_g=\pr_Y\) for every \(g\in G\), we may subtract the right-hand side from \(F\). By linearity and rescaling, we may assume that \(F\) is real, \(|F|\le1\) and \(\int F(x,y)\,d\rho_y(x)=0\) almost everywhere. The measures \(F^+\rho\) and \(F^-\rho\) then agree on \(T\)-invariant sets by Lemma~\ref{invariants}\textup{(ii)}. By Lemma~\ref{matching}, there are finite positive measures \(\xi_k\) such that
\[
 F^+\rho=\sum_{k\in G}\xi_k,\qquad F^-\rho=\sum_{k\in G}(T_k)_*\xi_k.
\]
If \(N\subseteq\Omega\) is a \(\rho\)-null Borel set, then
\[
 \int_{T_t N} f_t\,d\lambda=\rho(N)=0\qquad(t\in G).
\]
By countability of \(G\), for \(\lambda\)-almost every \(\omega\) and all \(t,n\) we have \(q_n(\omega,t)=0\) whenever \(T_{t^{-1}}\omega\in N\). Thus two bounded Borel functions that agree \(\rho\)-almost everywhere have the same averages \(\lambda\)-almost everywhere. For \(0\le\xi\le\rho\), the Radon--Nikodym chain rule implies
\[
 f_t^\xi=f_t\cdot\left(\frac{d\xi}{d\rho}\circ T_{t^{-1}}\right),
 \qquad
 A_n\!\left(\frac{d\xi}{d\rho}\right)=\frac{S_n^\xi}{S_n}
 \quad\lambda\text{-a.e.}
\]
Using \(f_t^{(T_k)_*\xi_k}=f_{tk}^{\xi_k}\) and reindexing the sum for \(F^-\), we obtain
\[
 A_n F=\frac{1}{S_n}\sum_{k,t\in G}
       \bigl(\psi_n(t)-\psi_n(tk^{-1})\bigr)f_t^{\xi_k}.
\]
The series converges absolutely since \(S_n^{F^+\rho}+S_n^{F^-\rho}=S_n^{|F|\rho}\le S_n<\infty\) almost everywhere. For a nonempty finite set \(K\subset G\), we have by~\eqref{weights-shift}
\[
 \begin{aligned}
 &\frac{1}{S_n}\sum_{k\in K}\sum_{t\in G}
    |\psi_n(t)-\psi_n(tk^{-1})|f_t^{\xi_k}\\
 &\qquad\le \max_{k\in K}\bigl(e^{\ell(k)/n}-1\bigr)
      \frac{S_n^{F^+\rho}}{S_n}
 \le \max_{k\in K}\bigl(e^{\ell(k)/n}-1\bigr).
 \end{aligned}
\]
The absolute value of the remaining sum is bounded by \((S_n^{\alpha_K}+S_n^{\beta_K})/S_n\), where
\[
 \alpha_K=\sum_{k\notin K}\xi_k,\qquad
 \beta_K=\sum_{k\notin K}(T_k)_*\xi_k.
\]
Both measures are dominated by \(\rho\) and their masses tend to zero as \(K\uparrow G\). By~\eqref{tail}, the \(L^1(\rho)\)-norm of the remainder tends to zero uniformly in \(n\) along the chosen subsequence. For each finite \(K\), the contribution from \(k\in K\) tends to zero as \(n\to\infty\). Hence \(A_n F\to0\) in \(L^1(\rho)\).

By~\eqref{density-shift}, the factor \(J_a(\omega)\) cancels in the quotient defining \(q_n(T_a\omega,au)\). Applying~\eqref{weights-shift} to the numerator and denominator, we obtain
\[
 e^{-2\ell(a)/n}q_n(\omega,u)\le q_n(T_a\omega,au)\le e^{2\ell(a)/n}q_n(\omega,u).
\]
After the substitution \(t=au\) in~\eqref{avg}, it follows that
\[
  |(A_n F)(T_a\omega)-(A_n F)(\omega)|\le e^{2\ell(a)/n}-1.
\]
Consequently \(A_n F\to0\) in probability under every \((T_a)_*\rho\) and hence under any probability mixture of these translates by dominated convergence. A mixture with strictly positive weights is equivalent to \(\lambda\) by Lemma~\ref{weighted-densities}. This proves~\eqref{avg} after restoring the conditional mean. For any finite positive measure \(\zeta\ll\lambda\), convergence in \(\lambda\)-probability implies convergence in \(\zeta\)-measure. Since both sides of~\eqref{avg} are bounded by \(\|F\|_\infty\), the convergence holds in \(L^1(\zeta)\) as well.
\end{proof}

\section{Proof of the main theorem}\label{sec:proof}

We apply Proposition~\ref{finite} to measures on \(X\times G\) and \(X\times Y\), respectively, in the next two subsections.

\subsection{The product measure class}
Throughout this subsection we assume that \(\sigma_y\) is nonatomic for \(\nu\)-almost every \(y\), or equivalently that \(\Sigma(\Delta_X)=0\). We will prove that \(\Sigma\not\perp\mu\otimes\mu\).

Along the sequence of Lemma~\ref{scales}, we sample \(\omega=(x,y)\) with law \(\sigma\) and then \(t\) with conditional law \(q_n(\omega,\cdot)\) from~\eqref{sampling-kernel}. We denote the law of \((x,t)\) by \(\pi_n\) and the product of its marginals by \(\pi_n^0=\mu\otimes(\pi_n)_G\).

\begin{lem}\label{transport}
We have \(\pi_n\ll\pi_n^0\). For every finite symmetric \(S\subset G\) and every \(\delta>0\), the measures \(\pi_n\) admit the couplings in~\eqref{choice} with a common bound \(b\) on the number of choices for all sufficiently large \(n\).
\end{lem}
\begin{proof}
Since \(G\) is countable and each measure \(\pi_n(\,\cdot\times\{t\})\) is dominated by \(\mu\) and has mass \((\pi_n)_G(\{t\})\), we have \(\pi_n\ll\pi_n^0\).

For a finite symmetric \(S\subset G\) and \(\delta>0\), we choose \(0<2\eps<\delta\). For each \(s\in S\) we couple \(\omega,\omega'\) as in Corollary~\ref{rootcoupling}, so that \(\omega'=T_s U_v\omega\). By finiteness of \(S\), we can choose a finite symmetric set \(\mathcal V\subset\Gamma\) such that \(\Prob(v\notin\mathcal V)<\eps\) for all these couplings. On \(\{v\notin\mathcal V\}\) we draw \(t\) and \(t'\) independently from \(q_n(\omega,\cdot)\) and \(q_n(\omega',\cdot)\), respectively, and exclude this event from \(\mathcal E_s\).

For each \(w\in\mathcal V\), the measures \((U_w)_*\rho\) and \(\rho\) agree on \(T\)-invariant sets by Lemma~\ref{invariants}\textup{(ii)}, since both are absolutely continuous with respect to \(\lambda\) and have \(Y\)-marginal \(\nu\). Applying Lemma~\ref{matching} and pulling the source measures back by \(U_w\), we obtain
\begin{equation}\label{split}
 \rho=\sum_{k\in G}\alpha_k^w=\sum_{k\in G}\beta_k^w,\qquad
 \beta_k^w=(T_k U_w)_*\alpha_k^w.
\end{equation}
The measures in~\eqref{split} are independent of \(s\) and \(n\). For \(s\in S\), on \(\{v=w\}\) we have \(\omega'=R\omega\) with \(R=T_s U_w\). For \(t'=stk^{-1}\), \((T_{t'})_*\beta_k^w=R_*(T_t)_*\alpha_k^w\), whence
\begin{equation}\label{jacobian}
 f_{t'}^{\beta_k^w}(\omega')=J_R(\omega)f_t^{\alpha_k^w}(\omega),\qquad
 J_R(\omega)=\frac{d\bigl(R_*\lambda\bigr)}{d\lambda}(R\omega).
\end{equation}
By Lemma~\ref{invariants}\textup{(i)} the map \(R\) preserves the measure class of \(\lambda\). Since both \(\omega\) and \(\omega'\) have law \(\sigma\ll\lambda\), the identities hold almost surely on \(\{v=w\}\).

Conditionally on \((\omega,\omega',v)\) with \(v=w\), we use a maximal coupling~\cite[Definition~1 and proof of Lemma~2]{art} of the probability distributions on \(G\times G\) given by
\[
 p_n(t,k)=\frac{\psi_n(t)f_t^{\alpha_k^w}(\omega)}{S_n(\omega)},\qquad
 p'_n(t,k)=\frac{\psi_n(stk^{-1})f_{stk^{-1}}^{\beta_k^w}(\omega')}{S_n(\omega')}.
\]
By~\eqref{split} the maps \((t,k)\mapsto t\) and \((t,k)\mapsto stk^{-1}\) send the respective distributions to \(q_n(\omega,\cdot)\) and \(q_n(\omega',\cdot)\). For coupled pairs \((r,k)\) and \((r',k')\) with these laws, the resulting group elements are \(t=r\) and \(t'=sr'(k')^{-1}\).

For a finite nonempty symmetric \(K\subset G\), we take \(\mathcal E_s\) on \(\{v=w\}\) to be the event that \((r,k)=(r',k')\) and \(k\in K\). By~\eqref{jacobian},
\[
 p'_n(t,k)=
 \frac{J_R(\omega)S_n(\omega)}{S_n(\omega')}\,
 \frac{\psi_n(stk^{-1})}{\psi_n(t)}\,p_n(t,k).
\]
By~\eqref{weights-shift} the second factor lies between \(e^{-c_{s,K}/n}\) and \(e^{c_{s,K}/n}\) for \(k\in K\), where \(c_{s,K}=\ell(s)+\max_{k\in K}\ell(k)\). The first factor is independent of \((t,k)\). If it is at least one, then \(\min\{p_n,p'_n\}\ge e^{-c_{s,K}/n}p_n\) throughout \(G\times K\). Otherwise the same bound holds with \(p'_n\) on the right. By maximality,
\[
 \begin{aligned}
 \Prob(\mathcal E_s\mid\omega,\omega',v)
 &=\sum_{(t,k)\in G\times K}\min\{p_n(t,k),p'_n(t,k)\}\\
 &\ge e^{-c_{s,K}/n}\min\{p_n(G\times K),p'_n(G\times K)\}.
 \end{aligned}
\]

For \(w\in\mathcal V\) we use the tail densities
\[
 a_K^w=\sum_{k\notin K}\frac{d\alpha_k^w}{d\rho},
 \qquad b_K^w=\sum_{k\notin K}\frac{d\beta_k^w}{d\rho},
 \qquad H_K=\sum_{w\in\mathcal V}(a_K^w+b_K^w).
\]
By~\eqref{split} we may choose Borel versions with \(0\le a_K^w,b_K^w\le1\). On \(\{v=w\}\), we sum the formulas for \(p_n\) and \(p'_n\) over \(G\times K^c\) to obtain
\[
 p_n(G\times K^c)=(A_n a_K^w)(\omega),\qquad
 p'_n(G\times K^c)=(A_n b_K^w)(\omega').
\]
For the second equality we use the bijection \(t\mapsto stk^{-1}\) for each \(k\). Thus on \(\{v\in\mathcal V\}\),
\[
 \Prob(\mathcal E_s^c\mid\omega,\omega',v)
 \le 1-e^{-c_{s,K}/n}+(A_n a_K^v)(\omega)+(A_n b_K^v)(\omega').
\]
By nonnegativity, each of the last two terms is bounded by the corresponding sum over \(w\in\mathcal V\), even when \(v\) depends on both samples. Integrating and using \(\Law(\omega)=\Law(\omega')=\sigma\), we obtain
\[
 \Prob(\mathcal E_s^c)
 \le \Prob(v\notin\mathcal V)+1-e^{-c_{s,K}/n}+\int_\Omega A_n H_K\,d\sigma.
\]
By~\eqref{split} and finiteness of \(\mathcal V\), we can choose a nonempty finite symmetric \(K\) such that
\[
 \int_\Omega H_K\,d\rho
 =2\sum_{w\in\mathcal V}\sum_{k\notin K}\alpha_k^w(\Omega)<\eps.
\]
For this \(K\), \(H_K\) is independent of \(s,n\) and bounded by \(2|\mathcal V|\). By Lemma~\ref{average} and \(\sigma\ll\lambda\),
\[
 \int_\Omega A_n H_K\,d\sigma
 \longrightarrow \int_Y\int_X H_K(x,y)\,d\rho_y(x)\,d\nu(y)
 =\int_\Omega H_K\,d\rho,
\]
where we used \(\sigma_Y=\rho_Y=\nu\). Since \(S\) is finite, \(\Prob(\mathcal E_s^c)<2\eps<\delta\) for all \(s\in S\) and all sufficiently large \(n\).

On \(\mathcal E_s\) we have \(t'=stk^{-1}\) and \(t=s^{-1}t'k\) for some \(k\in K\). Thus the maps \(\phi_{s,k}(t)=stk^{-1}\), indexed by \(k\in K\), satisfy~\eqref{choice} with reverse index \(k^{-1}\in K\). After transposing or symmetrizing the couplings as prescribed after~\eqref{choice}, we may take \(b=|K|\).
\end{proof}

\begin{lem}\label{separate}
For the map \(\Psi(x,t)=(x,t^{-1}x)\), we have
\begin{equation}\label{double}
 \Psi_*\pi_n\longrightarrow L=\int_Y\sigma_y\otimes\rho_y\,d\nu(y),
 \qquad \Psi_*\pi_n^0\longrightarrow\mu\otimes\mu
\end{equation}
on all finite unions of measurable rectangles in \(X\times X\).
\end{lem}
\begin{proof}
For the first limit in~\eqref{double} on a rectangle \(B_1\times B_2\), we take \(F(x,y)=\one_{B_2}(x)\). Since \(\sigma\ll\lambda\), we obtain from the \(L^1(\sigma)\) convergence in Lemma~\ref{average}
\[
 \begin{aligned}
  (\Psi_*\pi_n)(B_1\times B_2)
 &=\int_\Omega \one_{B_1}(x)(A_n F)(\omega)\,d\sigma(\omega)\\
 &\longrightarrow\int_Y \sigma_y(B_1)\rho_y(B_2)\,d\nu(y)=L(B_1\times B_2).
 \end{aligned}
\]
By finite additivity this convergence holds on finite unions of measurable rectangles.

For each \(h\in G\), the graph of \(x\mapsto h^{-1}x\) is \(L\)-null, since
\[
 L\bigl(\{(x,x')\in X\times X:x'=h^{-1}x\}\bigr)
 =\int_Y\int_X \sigma_y(\{hx'\})\,d\rho_y(x')\,d\nu(y)=0.
\]
For a finite partition \(\PP\) of \(X\), the event \(t=h\) implies that \((x,t^{-1}x)\) lies in \(\bigcup_{B\in\PP}hB\times B\). Thus
\[
  \limsup_{n\to\infty}(\pi_n)_G(\{h\})\le L\Bigl(\bigcup_{B\in\PP}(hB\times B)\Bigr).
\]
Along a refining sequence of finite Borel partitions separating points, the right-hand side decreases to the mass of the graph. Hence \((\pi_n)_G(F)\to0\) for every finite \(F\subset G\). By mixing of the Bernoulli shift,
\[
 (\Psi_*\pi_n^0)(B_1\times B_2)
 =\sum_{t\in G}(\pi_n)_G(\{t\})\,\mu(B_1\cap tB_2)
 \longrightarrow\mu(B_1)\mu(B_2).
\]
The second limit likewise extends to finite unions.
\end{proof}

\begin{prop}\label{product}
If \(\sigma_y\) is nonatomic for \(\nu\)-almost every \(y\), then the \(A\)-\(A\) spectral measure class of \(\K\) is \([\mu\otimes\mu]\).
\end{prop}
\begin{proof}
In view of Lemma~\ref{transport}, we may apply~\eqref{tv-limit} to the limits in Lemma~\ref{separate} and conclude that \(L\not\perp\mu\otimes\mu\). Since \(\rho_y\ll\lambda_y\) almost everywhere, we have by Lemma~\ref{invariants}\textup{(i)} and~\eqref{pair-law}
\[
 L\ll\int_Y\sigma_y\otimes\lambda_y\,d\nu(y)
   =\sum_{g\in G}p_g(\id_X\times g)_*\Sigma.
\]
If \(\Sigma\perp\mu\otimes\mu\), the countable sum on the right would also be singular, since each \(\id_X\times g\) preserves \(\mu\otimes\mu\). Hence \(\Sigma\not\perp\mu\otimes\mu\). For any control measure \(\eta\) of the \(A\)-\(A\) bimodule \(\K\), we have \(\Sigma\ll\eta\) by~\eqref{pair-law}. Thus \(\eta\not\perp\mu\otimes\mu\), and by Lemma~\ref{fusion}\textup{(ii)} with \(\HH=L^2(M)\) and \(C=A\) we conclude that \(\eta\sim\mu\otimes\mu\).
\end{proof}

\subsection{Singularity of the \texorpdfstring{\(D\)-\(A\)}{D-A} spectral measure class}
The following argument applies to any Cartan subalgebra \(D\subset M\). We use the singularity of \(\sigma\) and the asymptotic invariance in Lemma~\ref{near} to compare the spectral measure of \(e_s\ot_D1\) with the product of its marginals.

\begin{prop}\label{mixed}
For all \(s<1\) sufficiently close to one, the \(D\)-\(A\) spectral measure class of \(\HH_s\ot_D L^2(M)\) is singular with respect to \(\nu\otimes\mu\).
\end{prop}
\begin{proof}
If the conclusion fails, then by Lemmas~\ref{irreducible}\textup{(ii)} and~\ref{fusion}\textup{(ii)}, we may choose a sequence \(s_j\uparrow1\) along which the \(D\)-\(A\) spectral measure class of \(\HH_{s_j}\ot_D L^2(M)\) is \([\nu\otimes\mu]\).

The disintegration of \(\iota_s\) over the first coordinate, corresponding to the right action of \(D\), is \(\iota_s(dy,dy')=\nu(dy)\kappa_{s,y}(dy')\). For every \(v\in\Gamma\) the measures \(\iota_s\) and \((v\times v)_*\iota_s\) have the same first marginal \(\nu\). Their conditional measures over \(vy\) are \(\kappa_{s,vy}\) and \(v_*\kappa_{s,y}\) respectively. We take the densities on each such fiber with respect to \(\kappa_{s,vy}+v_*\kappa_{s,y}\). Integrating their absolute difference first in the second variable and using Lemma~\ref{near}, we obtain
\begin{equation}\label{kernelv}
 \int_Y\|\kappa_{s,vy}-v_*\kappa_{s,y}\|_{\mathrm{TV}}\,d\nu(y)
 =\|\iota_s-(v\times v)_*\iota_s\|_{\mathrm{TV}}
 \longrightarrow0\qquad(s\uparrow1).
\end{equation}

With the \(X\)-coordinate first, the joint spectral measure of \(e_s\ot_D1\) for the right action of \(A\) and the left action of \(D\) is given by
\begin{equation}\label{mixedlaw}
        \widetilde\pi_s(dx,dy')=\int_Y\sigma_y(dx)\kappa_{s,y}(dy')\,d\nu(y).
\end{equation}
Indeed, by~\eqref{tensor-inner} and~\eqref{joint}, for \(d\in D\) and \(f\in A\) we have
\[
 \langle d(e_s\ot_D1)f,e_s\ot_D1\rangle
 =\langle d e_s E_D(f),e_s\rangle
 =\int_{Y\times Y} E_D(f)(y)d(y')\,d\iota_s(y,y').
\]
By~\eqref{mixedlaw}, the marginals of \(\widetilde\pi_s\) are \(\mu\) and \(\nu\). Since the coordinate flip sends \(\nu\otimes\mu\) to \(\mu\otimes\nu\), the assumed equivalence of spectral measure classes implies \(\widetilde\pi_{s_j}\ll\mu\otimes\nu\).

For a measurable rectangle \(B\times C\), we have by~\eqref{joint},~\eqref{mixedlaw} and~\eqref{noise}
\[
 \begin{aligned}
 |\widetilde\pi_s(B\times C)-\sigma(B\times C)|
 &\le\int_{Y\times Y}|\one_C(y')-\one_C(y)|\,d\iota_s(y,y')\\
 &=\|\one_C e_s-e_s\one_C\|^2\longrightarrow0\qquad(s\uparrow1).
 \end{aligned}
\]
Thus \(\widetilde\pi_s\) converges to \(\sigma\) on every finite union of measurable rectangles.

For each \(g\in G\), we couple two samples from \(\sigma\) by Corollary~\ref{rootcoupling}, so \(x_2=gx_1\) and \(y_2=vy_1\). Conditionally on \((x_1,y_1,x_2,y_2,v)\), we sample \((vy'_1,y'_2)\) from a maximal coupling of \(v_*\kappa_{s,y_1}\) and \(\kappa_{s,y_2}\). The coupling can be chosen measurably by the kernel construction in~\cite[Definition~1 and proof of Lemma~2]{art}. Under this conditioning, \(y'_i\) has law \(\kappa_{s,y_i}\) for \(i=1,2\). Hence each \((x_i,y'_i)\) has law \(\widetilde\pi_s\), even though \(v\) may depend on both samples.

For a finite symmetric set \(F\subset\Gamma\), we define the event \(\mathcal E_g=\{v\in F,\ y'_2=vy'_1\}\). On \(\mathcal E_g\) the two samples satisfy~\eqref{choice} with the transformations in \(F\). By maximality of the coupling,
\[
 \Prob(y'_2\ne vy'_1\mid x_1,y_1,x_2,y_2,v)
 =\tfrac12\|v_*\kappa_{s,y_1}-\kappa_{s,y_2}\|_{\mathrm{TV}}.
\]
Since \(\Prob(y_1\in B,v=w)\le\nu(B)\) for every \(w\in F\), we obtain
\[
  \Prob(\mathcal E_g^c)\le \Prob(v\notin F)
   +\tfrac12\sum_{w\in F}\int
      \|w_*\kappa_{s,y}-\kappa_{s,wy}\|_{\mathrm{TV}}\,d\nu(y).
\]
Given a finite symmetric \(S\subset G\) and \(\delta>0\), we choose a single finite symmetric \(F\) so that the first term is less than \(\delta/2\) for every \(g\in S\). With this choice of \(F\) we apply~\eqref{kernelv} at \(s=s_j\). The second term is then less than \(\delta/2\) for all sufficiently large \(j\). With \(v^{-1}\) as the reverse choice and the convention after~\eqref{choice}, we obtain the required couplings with \(b=|F|\).

Thus the measures \(\widetilde\pi_{s_j}\) satisfy the hypotheses of Proposition~\ref{finite}. Since \(\widetilde\pi_{s_j}\) converges to \(\sigma\) on finite unions of measurable rectangles and \(\widetilde\pi_{s_j}^0=\mu\otimes\nu\), we obtain \(\sigma\not\perp\mu\otimes\nu\) from~\eqref{tv-limit} with the identity map. This contradicts Corollary~\ref{singular}.
\end{proof}

\subsection{The countable case and separable reduction}

\begin{thm}[Main Theorem]\label{main}
\MainTheoremStatement
\end{thm}
\begin{proof}
For a Cartan subalgebra \(D\subset M\), we assume for a contradiction that \(\Sigma(\Delta_X)=0\). Then \(\sigma_y\) is nonatomic for \(\nu\)-almost every \(y\). By Proposition~\ref{product} and Lemma~\ref{fusion}\textup{(ii)}, \(\K\) contains a vector with \(A\)-\(A\) spectral measure \(\mu\otimes\mu\). We apply Proposition~\ref{transfer} with \(W=\K\) and \(C=A\). For every \(0<s<1\) there is a vector \(\xi\in\HH_s\ot_M\K\) whose \(D\)-\(A\) spectral measure satisfies \(\mu_\xi\not\perp\nu\otimes\mu\). Using associativity and the canonical identification \(\HH_s\ot_M L^2(M)\simeq\HH_s\), we obtain
\[
             \HH_s\ot_M\K
               = \HH_s\ot_M(L^2(M)\ot_D L^2(M))
               \simeq \HH_s\ot_D L^2(M).
\]
The isomorphism intertwines the left action of \(D\) and the right action of \(A\). For \(s\) sufficiently close to one, the existence of \(\xi\) contradicts Proposition~\ref{mixed}. Hence \(\Sigma(\Delta_X)>0\), so \(D\) is unitarily conjugate to \(A\) by Lemma~\ref{diagonal-criterion}.
\end{proof}

\begin{cor}\label{oe}
Suppose that \(G\) and \(\Lambda\) are countable groups, \(G\curvearrowright(X,\mu)\) is as in Theorem~\ref{main}, and \(\Lambda\curvearrowright(Z,\eta)\) is a free ergodic pmp action on a standard probability space. Then
\[
 L^\infty(Z)\rtimes\Lambda\cong L^\infty(X)\rtimes G
\]
implies that the actions are orbit equivalent and that \(\beta_n^{(2)}(G)=\beta_n^{(2)}(\Lambda)\) for every \(n\ge0\).
\end{cor}
\begin{proof}
An isomorphism from \(L^\infty(Z)\rtimes\Lambda\) onto \(M\) carries \(L^\infty(Z)\) onto a Cartan subalgebra of \(M\). By Theorem~\ref{main}, we may compose it with an inner automorphism of \(M\) so that it carries \(L^\infty(Z)\) onto \(A\). The actions are then orbit equivalent by Singer's theorem~\cite{singer}. By Gaboriau's theorem~\cite[Corollary~3.16]{gaboriau}, the \(\ell^2\)-Betti numbers of each group coincide with those of the common orbit equivalence relation.
\end{proof}

\begin{cor}\label{general}
Suppose that \(G\) is an arbitrary nonamenable discrete group and \(G\curvearrowright(X,\mu)=(X_0,\mu_0)^G\) is the Bernoulli shift with nontrivial standard probability base \((X_0,\mu_0)\). Then \(A=L^\infty(X,\mu)\) is a Cartan subalgebra of \(M=A\rtimes G\), and for every Cartan subalgebra \(D\subset M\) there exists a unitary \(u\in M\) such that \(uDu^*=A\).
\end{cor}
\begin{proof}
For a countable subgroup \(H\le G\), we denote the corresponding algebras by \(A_H=L^\infty(X_0^H)\) and \(M_H=A_H\rtimes H\subset M\). By the Følner criterion, \(G\) contains a countable nonamenable subgroup \(H_0\). Every von Neumann subalgebra of \(M\) with separable predual lies in some \(M_H\) with \(H\supseteq H_0\). Indeed, each element of \(M\) has at most countably many nonzero Fourier coefficients by square summability. Each coefficient is an \(L^2\)-limit of a sequence of cylinder functions. Thus the Fourier supports and coordinate sets of a countable generating family together with \(H_0\) generate a countable subgroup \(H\). For each generator \(x\), all terms of its Fourier series belong to \(M_H\), so \(E_{M_H}(x)=x\) by \(L^2\)-convergence.

For \(z\in Z(M)\), the algebra \(W^*(z)\) has separable predual, so \(z\in M_H\) for some countable \(H\supseteq H_0\). Hence \(z\in Z(M_H)=\mathbb C1\). The finite factor \(M\) contains the \(\mathrm{II}_1\) factor \(M_{H_0}\) and is therefore of type \(\mathrm{II}_1\).

We claim that \(A_H'\cap M=A\) for every countably infinite subgroup \(H\le G\). For a measurable \(E_0\subset X_0\) with \(a=\mu_0(E_0)\in(0,1)\), we define \(b_i(x)=\one_{E_0}(x_i)\) for \(i\in G\). For \(z\in A_H'\cap M\), the Fourier coefficients \(a_g=E_A(zu_g^*)\) satisfy
\[
 a_g(b_i-b_{gi})=0\qquad(i\in H).
\]
If \(g\ne1_G\), the infinitude of \(H\) allows us to choose \(i_j\in H\) so that the pairs \(\{i_j,gi_j\}\) are pairwise disjoint. Indeed, if \(F\) is the union of the pairs already chosen, then \(\{i,gi\}\cap F=\varnothing\) for every \(i\in H\setminus(F\cup g^{-1}F)\). By independence,
\[
 \mu\Bigl(\bigcap_{i\in H}\{b_i=b_{gi}\}\Bigr)
 \le \bigl(a^2+(1-a)^2\bigr)^n\qquad(n\ge1),
\]
where the bound uses the first \(n\) pairs. Hence \(a_g=0\) for \(g\ne1_G\), proving the claim. In particular, \(A\) is maximal abelian in \(M\). The canonical group unitaries normalize \(A\) and generate \(M\) together with \(A\), so \(A\) is Cartan.

For an arbitrary Cartan subalgebra \(D\subset M\), we construct an increasing sequence of countable subgroups starting with \(H_0\). Given \(H_n\), we apply Cameron's separable reduction~\cite[Proposition~3.1 and condition~(iii) in its proof]{cameron} to \(D\subset M\) with initial subalgebra \(M_{H_n}\) and the zero \(2\)-cocycle. We obtain a subfactor \(P_n\) with separable predual and then choose a countable subgroup \(H_{n+1}\supseteq H_n\) such that
\[
 M_{H_n}\subset P_n\subset M_{H_{n+1}},\qquad
 D\cap P_n\ \text{is Cartan in }P_n.
\]
Moreover, \(P_n\) is generated by unitaries in \(P_n\cap\N_M(D)\).

For \(H=\bigcup_n H_n\), we have \(M_H=(\bigcup_n P_n)''\) by density of finite Fourier sums with cylinder coefficients. The unitaries in \(\bigcup_n(P_n\cap\N_M(D))\) generate \(M_H\) and normalize \(D_H=D\cap M_H\). For \(x\in D_H'\cap M_H\),
\[
 E_{P_n}(x)\in(D\cap P_n)'\cap P_n=D\cap P_n\subset D_H.
\]
Since \(E_{P_n}(x)\to x\) in \(L^2\), we obtain \(x\in D_H\). Thus \(D_H\) is Cartan in \(M_H\).

Since \(H\) is countable and contains the nonamenable subgroup \(H_0\), we may apply Theorem~\ref{main} to \(D_H\subset M_H\). Thus there exists a unitary \(u\in M_H\) with \(uD_Hu^*=A_H\). By the claim,
\[
 A_H=uD_H u^*\subset uDu^*\subset A_H'\cap M=A.
\]
Since \(uDu^*\) is maximal abelian, \(uDu^*=A\).
\end{proof}

\subsection*{AI Use Statement}
The author used ChatGPT (OpenAI) to explore the constructions, check calculations and assist in preparing the manuscript. The author takes full responsibility for the contents of this paper.

\medskip
\noindent
Yafei Zhao\\
Department of Mathematics\\
Zhejiang International Studies University\\
Hangzhou 310023, China\\
E-mail address: \href{mailto:yfzhao@zisu.edu.cn}{yfzhao@zisu.edu.cn}

\end{document}